\documentclass[12pt]{amsart}

\usepackage[dvipsnames]{xcolor}
\usepackage[colorlinks,citecolor=ForestGreen,urlcolor=blue]{hyperref}
\usepackage{amsmath, amssymb, amsfonts, mathtools}
\usepackage{longtable}
\usepackage{graphicx}
\usepackage{paralist}
\usepackage{csquotes}
\usepackage{dsfont}
\usepackage{pdflscape}
\usepackage{morefloats}
\usepackage{nccfoots}
\usepackage{enumitem, calc} 
\usepackage{tikz}
\usepackage[round]{natbib}
\usepackage{booktabs}
\usepackage{xcolor}
\allowdisplaybreaks

\usepackage{setspace}
\newcommand{\Var}{{\operatorname{Var}}}
\newcommand{\Cov}{{\operatorname{Cov}}}

\newcommand{\ms}{{\operatorname{ms}}}

\newcommand{\bbr}{\mathbb{R}}
\newcommand{\bbz}{\mathbb{Z}}
\newcommand{\bbn}{\mathbb{N}}
\newcommand{\bbe}{\mathbb{E}}
\newcommand{\bbp}{\mathbb{P}}
\newcommand{\ca}{\mathcal{A}}
\newcommand{\cf}{\mathcal{F}}

\newcommand{\abs}[1]{\left| #1 \right|}
\newcommand{\norm}[1]{\left\| #1 \right\|}
\newcommand{\indicator}[1]{1_{\{ #1 \}}}

\newcommand{\brackets}[1]{\left( #1 \right)}
\newcommand{\floor}[1]{\lfloor #1 \rfloor}

\newcommand{\ignore}[1]{}

\theoremstyle{plain}
\newtheorem{theorem}{Theorem}[section]
\newtheorem{corollary}[theorem]{Corollary}
\newtheorem{lemma}[theorem]{Lemma}
\newtheorem{proposition}[theorem]{Proposition}
\newtheorem{assumption}[theorem]{Assumption}

\theoremstyle{definition}
\newtheorem{definition}[theorem]{Definition}

\theoremstyle{remark}
\newtheorem{remark}[theorem]{Remark}

\makeatletter
\newcommand*{\defeq}{\mathrel{\rlap{%
                     \raisebox{0.3ex}{$\m@th\cdot$}}%
                     \raisebox{-0.3ex}{$\m@th\cdot$}}%
                     =}
\makeatother

\makeatletter
\newcommand*{\eqdef}{=\mathrel{\rlap{%
                     \raisebox{0.3ex}{$\m@th\cdot$}}%
                     \raisebox{-0.3ex}{$\m@th\cdot$}}%
                     }
\makeatother

\usepackage{listings}
\begin{document}
\title[]
{The Symbolic Correlation Integral: From Functional Limit Theory to Change-Point Detection} 
\author[A. Silbernagel]{Angelika Silbernagel}
\author[M. Ruiz Mar\'in]{Manuel Ruiz Mar\'in}
\author[A. Schnurr]{Alexander Schnurr}
\thanks{
Angelika Silbernagel wishes to express her thanks to Martin Wendler and Jeffrey Wooldridge for their respective insights regarding the assumptions made in the respective invariance principles.
Manuel Ruiz Mar\'in is grateful to the support of a grant from 814 the Spanish Ministry of Science, Innovation and Universities PID2022-136252NB-I00 founded by MICI815U/AEI/10.13039/501100011033 and by the European Regional Development Fund (FEDER, EU).
}
\today

\address{A.S., Department of Mathematics and Statistics, Helmut Schmidt University, Hamburg, Germany}
\email{silbernagel@hsu-hh.de}

\address{M.R.M., Department of Quantitative Methods, Law and Modern Languages, Universidad Politécnica de Cartagena, Cartagena, Spain}

\address{A.S., Department Mathematik, Universit\"at Siegen, Siegen, Germany}


\begin{abstract}
We consider the symbolic correlation integral $S^d$ which is defined using the concept of ordinal patterns. It can be estimated by the second order U-statistic $S^d_n$ which -- loosely speaking -- measures the degree of recurrence of OPs in a data set. Since the classical setting of 1-approximating functionals demands the existence of first moments, we work under a more general  framework, namely near-epoch dependence in probability. This allows us to incorporate heavy-tailed distributions. In this framework we prove a strong law of large numbers and a functional limit theorem for the estimator $S_n^d$ under a (mild) regularity condition. Additionally, we provide a consistent estimator of the corresponding long-run variance. As an application we consider a CUSUM-type test for change-points within a single time series. The applicability of this test is emphasized by a detailed simulation study. 
\end{abstract}
\maketitle

\section{Background and Introduction}\label{backintro}

Ordinal patterns (OPs) were used to analyze the complexity of data sets via so called permutation entropy in the seminal paper by \cite{ban_pom_02}. The concept originated in the theory of dynamical systems and has been applied to time series analysis since the early stages of its development.

Loosely speaking, OPs describe the `up and down behavior' of the values in data sets. Here, we give the definition of OPs in its rank representation. There are other ways to encode patterns in the literature, with their respective advantages and disadvantages discussed by \cite{schn_sil_23}. 

\begin{figure}[ht]
	\centering
	 \includegraphics[width=\textwidth]{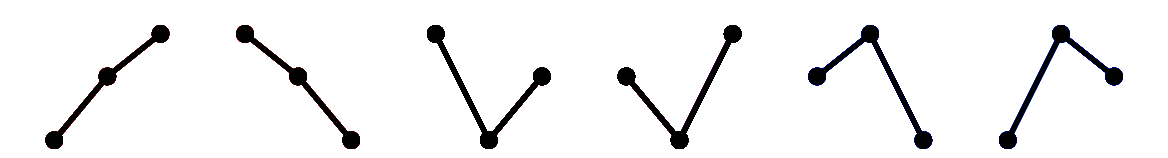}
	 (1,2,3) \hspace{11mm} (3,2,1) \hspace{11mm} (3,1,2) \hspace{11mm} (2,1,3) \hspace{11mm} (2,3,1) \hspace{11mm} (1,3,2)
	 \caption{The six OPs of length $d=3$.}\label{6patterns}
	 \end{figure}

\begin{definition}
\label{defOP}
    For every vector $x= (x_1, \dots, x_d) \in \bbr^d$ the corresponding \emph{ordinal pattern} $\Pi(x) = (r_1, \dots, r_d) \in S_d$  of length $d\geq2$ is defined by 
    \begin{equation*}
        r_j < r_k \iff x_j <x_k \quad (\text{or } x_j = x_k \text{ and } j < k)
    \end{equation*}
    for all $j, k \in \{1, \dots, d\}$ where $S_d$ denotes the permutations of order $d$ (cf.\ Figure \ref{6patterns}).
\end{definition}

Applications of OPs include the analysis of financial data (cf.\ \citealp{schn_14}), EEG data (cf.\ \citealp{micali_26}), sunspot numbers (cf.\ \citealp{ban_shi_07}) and speech signals (cf.\ \citealp{ban_05}). Additionally they have been used to estimate the Hurst parameter (cf.\ \citealp{sin_kel_11}) and for tests on independence (cf.\ \citealp{wei_22}). For an overview on different areas of application, see \cite{sil_schn_24b}. 

Using OPs has the following advantages: The method is robust with respect to small perturbations as well as measurement errors, since it relies solely on the ordinal structure of the data sets. Furthermore, the method can be implemented efficiently and often admits an intuitive interpretation. 

In all that follows, we will use the term data set for real world data or simulated values and time series respectively stochastic process for the theoretical concept, that is, a sequence $(X_t)=(X_t)_{t\in\bbz}$ of random variables defined on a common probability space $(\Omega, \cf, \bbp)$. 
So let $(X_t)$ be an $\bbr$-valued and continuously distributed stationary time series. As we are interested in the sequence of OPs stemming from the original time series $(X_t)$, it is convenient to consider the modified time series $(\overline{X}_t)=(\overline{X}_t)_{t\in\bbz}$ which is defined in such a way that each component $\overline{X}_t:={(X_t,..., X_{t+d-1})^\top}$ consists of $d$ consecutive components of the original time series $(X_t)$.

Let $F$ denote the cumulative distribution function (cdf) of a $d$-dimensional random vector $X$ and let $\Pi : \bbr^d \rightarrow S_d$ be the function which assigns each vector its OP.
The \emph{symbolic correlation integral (SCI)} is defined as 
\begin{equation*}
    \label{eq: definiton SCI}
    S^d := \int_{\bbr^d} \int_{\bbr^d} \indicator{\Pi(x)=\Pi(y)}\ dF(x)\ dF(y).
\end{equation*}
It has been proposed by \cite{Caballero2019} and is highly inspired by the well-known classical correlation integral proposed by \cite{gra_pro_83}, but has the advantage that it does not depend on some a-priori selection (for more details, see \citealp{schn_sil_mar} and the references given therein). \cite{schn_sil_mar} have shown that the SCI is closely related to the R\'enyi-2 permutation entropy (RPE) and, form a practical point of view, they can be used interchangeably.

The SCI $S^d$ can be estimated by the entity 
$$
    S_n^d := \frac{2}{n(n-1)} \sum_{1\leq j < k \leq n} \indicator{\Pi(\overline{X}_j)=\Pi(\overline{X}_k)}
$$
which measures the degree of recurrence of OPs in a time series. This is a second-order U-statistic with symmetric kernel $h : \bbr^d \times \bbr^d \rightarrow \{0,1\}$ given by $h(x,y) = \indicator{\Pi(x)=\Pi(y)}$. 
Let us mention that $S_n^d$ is closely related to the sample index of qualitative variation according to \cite{kva_95} (see \citealp{weis_mar_kel_mat_22}).

Limit theorems for this statistic have been proven for the i.i.d.\ case by \citet{wei_22}, as well as for $1$-approximating functionals of absolutely regular processes in \cite{schn_sil_mar}. The i.i.d.\ case leads to a so-called quadratic form distribution in the limit, while the statistic has been shown to be asympotically normally distributed in case of $1$-approximating functionals. Let us point out that even though the i.i.d.\ case is contained in the class of approximating functionals of absolutely regular processes, these results do not lead to a contradiction as the respective convergence rates under consideration are different. 
Namely, \citet{schn_sil_mar} have shown that the normal distribution obtained in the limit is degenerate if the marginal OP distribution is discretely uniform (which is true in the i.i.d.\ case), that is, the limit variance is equal to zero. \citet{wei_22}, on the other hand, has scaled by $n$ instead of $\sqrt{n}$ leading to a quadratic form distribution in the limit. 

Let us point out that there exist scenarios other than i.i.d.\ which lead to a uniform OP distribution. This includes the MA($q$) model with equal weights and OP-length $d=2$ as well as certain stationary Gaussian processes with $d=3$ (see \citealp{ban_shi_07} as well as the discussion in \citealp[p.~7f]{sil_wei_26}). Their asymptotics have not yet been covered by the literature with regard to the symbolic correlation integral except for the degenerate case discussed by \citet{schn_sil_mar}. 

Beyond the study of its asymptotic properties, the $S_n^d$ has proved to be a useful tool for several problems of statistical inference. 
Concretely, \citet{weis_mar_kel_mat_22} considered the $S_n^d$ as a benchmark in their comparative study of nonparametric tests for serial dependence. In the context of complexity analysis, \citet{schn_sil_mar} exploited the asymptotic properties of the $S_n^d$ to construct a test for comparing  the complexity of two time series, illustrating its applicability to EEG data in the context of epileptic seizures. More recently, \citet{bet_mic_rui_26} have used the $S_n^d$ to develop a unified framework for testing temporal symmetries in time series. Their approach relies on the difference between the symbolic correlation integral associated with the original OP distribution and that associated with a symmetrized distribution induced by a partition of the symmetric group. Depending on the choice of the partition, the resulting tests allow for the  investigation of time reversibility, reflection symmetry, their joint action, and departures from uniformity of the OP distribution. The authors illustrate the applicability of their methodology by investigating temporal irreversibility in the logarithmic returns of the S\&P~500 index and in RR-interval time series obtained from heart rate recordings. These contributions motivate the use of the $S_n^d$ not only for characterizing the dynamics of time series but also for investigating the temporal stability of such dynamics within a single data set.

Against this background, a natural question is whether 
the statistic $S_n^d$ can be used to detect change-points within a single time series. To this end, we 
need to go beyond the existing central limit theorems 
and establish the sequential asymptotic behavior of 
$S_n^d$. At the same time, we aim to extend the scope 
of the existing asymptotic theory to a broader class 
of short-range dependent processes. Although 
approximating functionals of mixing processes provide 
a fairly general framework for modeling short-range 
dependence, they require the existence of first moments, 
which may be restrictive when dealing with heavy-tailed 
data. To overcome this limitation, we resort to the 
concept of near-epoch dependence in probability or $\bbp$-near-epoch dependence, introduced by \citet{deh_vog_wen_wie_17}, 
which allows us to accommodate processes without 
imposing moment conditions on the underlying 
observations.

Within this more general dependence framework, we 
establish a strong law of large numbers and a functional 
limit theorem for $S_n^d$. As we shall see, applying 
the $\bbp$-near-epoch dependence framework to our statistic requires 
an additional regularity condition on the distributions 
of pairwise differences of the underlying process 
$(X_t)$. We show that this condition is satisfied 
under natural assumptions in the context of OPs. 
Furthermore, we establish the consistency of an 
estimator of the corresponding long-run variance. 
In the non-degenerate case, these results provide the 
theoretical foundation for a nonparametric CUSUM-type 
procedure for detecting change-points within a single time series and for estimating the location of a change-point.

The paper is structured as follows: In the subsequent section, we provide a brief introduction to the concept of $\bbp$-near-epoch dependence. In this framework, we provide a strong law of large numbers and an invariance principle for U-statistics in Section 3. In Section 4, we introduce an additional assumption allowing us to use the limit results on our estimator $S_n^d$. The problem of estimating the long-run variance is tackled in Section 5 while in Section 6 we provide a test for change-points in a single time series based on the methods developed in the previous sections. The null hypothesis of the test is that the SCI remains constant over time. An extensive simulation study is also contained. A short section on conclusion and outlook rounds out the paper. Several mathematical details and proofs are contained in Appendices A to C.  

\section{Near-Epoch Dependence in Probability}

In this section, we give a brief exposition of the dependence concepts underlying this piece of work and investigate whether this structure is preserved by the application of OPs. This result will be necessary in order to derive the asymptotic distribution of the estimator $S_n^d$ in Section~\ref{section: SCI asymptotic}. Throughout this paper, we assume all random variables to be defined on a common probability space $(\Omega, \mathcal{F}, \bbp)$. 

The \emph{absolute regularity coefficient} $\beta(\mathcal{A}, \mathcal{B})$ is a measure of dependence between two sub-$\sigma$-fields $\mathcal{A}, \mathcal{B}\subset \mathcal{F}$ and is defined as
\[
    \beta(\mathcal{A}, \mathcal{B}) = \bbe \sup_{B \in \mathcal{B}} |\bbp(B|\mathcal{A}) - \bbp(B)| \in [0,1].
\]
It equals $0$ if and only if $\mathcal{A}$ and $\mathcal{B}$ are independent.
We denote by $|\cdot|_1$ the taxi-norm.

\begin{definition}
\label{definition: P-NED}
    For $d, r \geq 1$, let $(X_t)$ and $(Z_t)=(Z_t)_{t\in\bbz}$ be $d$- and $r$-variate stochastic processes on $(\Omega, \mathcal{F}, \bbp)$, respectively, such that the ($d+r$)-variate process $((X_t, Z_t))=((X_t, Z_t))_{t\in\bbz}$ is stationary. For $k \leq l$, define the $\sigma$-fields $\ca_{k}^l:=\sigma(Z_k,...,Z_l)$, where also $k = -\infty$ and $l=\infty$ are permitted.
    \begin{enumerate}[label=(\roman*)]
        \item The process $(Z_t)$ is called \emph{absolutely regular} (or \emph{$\beta$-mixing}) if the absolute regularity coefficients
        $\beta_k = \beta(\ca^0_{-\infty}, \ca^\infty_k)$, $k\geq 1$,
        converge to zero as $k\to\infty$.
        \item The process $(X_t)_{t\in\bbz}$ is called \emph{near-epoch dependent in probability} or \emph{$\bbp$-near epoch dependent ($\bbp$-NED)} on a series $(Z_t)_{t\in\bbz}$ if 
        \begin{enumerate}
            \item there is a sequence of approximating constants $(a_k)_{k\in\bbn_0}$ with $a_k \to 0$ as $k\to\infty$,
            \item a sequence of functions $f_k : \bbr^{r\times(2k+1)} \to \bbr^d$, $k \in \bbn_0$, 
            \item and a non-increasing function $\Phi : \left]0, \infty\right[ \to \left]0, \infty\right[$ 
        \end{enumerate}
        such that
        \begin{equation}
        \label{eq: P-NED}
            \bbp(|X_0 - f_k(Z_{-k}, \ldots, Z_k)|_1 > \varepsilon) \leq a_k \Phi(\varepsilon)
        \end{equation}
        for all $k\in\bbn_0$ and $\varepsilon>0$.
    \end{enumerate}
\end{definition}

In other words, we say that $(Z_t)$ is absolutely regular if the expected influence of the past $(Z_t)_{t\leq0}$ on the future $(Z_t)_{t\geq k}$ vanishes asymptotically as $k\to\infty$.
Note that due to the assumed stationarity, the $\bbp$-NED condition~\eqref{eq: P-NED} is shift-invariant, i.e., 
\[
    \bbp(|X_t - f_k(Z_{t-k}, \ldots, Z_{t+k})|_1 > \varepsilon) = \bbp(|X_0 - f_k(Z_{-k}, \ldots, Z_k)|_1 > \varepsilon)
\]
for all $t\in\bbz$. 

\begin{remark}
    \begin{enumerate}[label=(\roman*)]
        \item As \citet{deh_vog_wen_wie_17} have noted, $\bbp$-NED is a weaker assumption than the $r$-approximating condition considered by \citet{borovkovaetal} (see \citealp[Appendix A]{deh_vog_wen_wie_17} for a throughout discussion).
        \item Especially with regard to the $r$-approximating condition considered by \citet{borovkovaetal}, it seems to be natural to consider the sequence of functions $f_k$ defined by the conditional expectation: By the Doob-Dynkin lemma there are functions $f_k, k \in \bbn_0,$ such that 
        \[
            f_k(Z_{-k}, \ldots, Z_k) := \bbe(X_0|Z_{-k}, \ldots, Z_k) = \bbe(X_0|\ca^k_{-k}) \quad \text{almost surely,}
        \]
        which only depend on the joint distribution $(X_0, Z_{-k}, \ldots, Z_k)$. The assumed stationarity then yields
        \[
            \bbe(X_t|Z_{t-k}, \ldots, Z_{t+k}) \overset{d}{=} \bbe(X_0|Z_{-k}, \ldots, Z_k)
        \]
        for all $t\in\bbz$ (see \citealp{schn_sil_mar}), \textbf{but not} $\bbe(X_0|Z_{-k}, \ldots, Z_k) \overset{d}{=} \bbe(X_0|Z_{t-k}, \ldots, Z_{t+k})$.
    \end{enumerate}
\end{remark}

The first question which arises is whether the new time series $(\overline{X}_t)$ inherits the $\bbp$-NED property of the original time series $(X_t)$.

\begin{proposition}
\label{proposition: heredity P-NED}
    If $(X_t)$ is $\bbp$-NED on $(Z_t)$, then the same holds true for $(\overline{X}_t)$. Furthermore, the convergence rate of the approximating constants remains the same.
\end{proposition}

The key point of the proof is that only the existence of functions $f_k$ is required.

\begin{proof}
    For $k\in\bbn_0$, define functions $f^d_k : \bbr^{k+1} \to \bbr$ by 
    \begin{align*}
        &f^d_k(Z_{-k}, \ldots, Z_k) \\
        &:= 
        \begin{cases}
            (f_k(Z_{-k}, \ldots, Z_k), f_{k-1}(Z_{-k+2}, \ldots, Z_k), \ldots, f_{k-d+1}(Z_{-k+2d-2}, \ldots, Z_k))^\top &\text{if } k \geq d-1, \\
            (f_k(Z_{-k}, \ldots, Z_k), f_{k-1}(Z_{-k+2}, \ldots, Z_k), \ldots, \underbrace{f_0(Z_0), \ldots, f_0(Z_0)}_{(d-k)\text{-times}})^\top &\text{if } k < d-1.
        \end{cases}
    \end{align*}
    In fact, in the course of the proof we will see that the choice of $f^d_k$ in case of $k<d-1$ does not matter.

    Let $\varepsilon>0$ be arbitrary but fixed. First, consider the case $k \geq d-1$. By definition and stationarity, it follows
    \begin{align*}
        \bbp(|\overline{X}_0 - f^d_k(Z_{-k}, \ldots, Z_k)|_1 > \varepsilon)
        &= \bbp\Bigl(\sum^{d-1}_{j=0}|X_j - f_{k-j}(Z_{-k+2j}, \ldots, Z_k)| > \varepsilon\Bigr) \\
        &\leq \bbp\Bigl(\bigcup^{d-1}_{j=0}\{|X_j - f_{k-j}(Z_{-k+2j}, \ldots, Z_k)| > \tfrac{\varepsilon}{d}\}\Bigr) \\
        &\leq \sum^{d-1}_{j=0} \bbp(|X_j - f_{k-j}(Z_{-k+2j}, \ldots, Z_k)| > \tfrac{\varepsilon}{d}) \\
        &= \sum^{d-1}_{j=0} \bbp(|X_0 - f_{k-j}(Z_{-(k-j)}, \ldots, Z_{k-j})| > \tfrac{\varepsilon}{d}).
    \end{align*}
    Since $(X_t)$ is $\bbp$-NED by assumption, we obtain
    \begin{equation*}
        \sum^{d-1}_{j=0} \bbp(|X_0 - f_{k-j}(Z_{-(k-j)}, \ldots, Z_{k-j})| > \tfrac{\varepsilon}{d})
        \leq \sum^{d-1}_{j=0} a_{k-j} \Phi(\tfrac{\varepsilon}{d})
        = \Phi(\tfrac{\varepsilon}{d}) \cdot \sum^{d-1}_{j=0} a_{k-j}.
    \end{equation*}
    Now suppose $k < d-1$ and let $\widetilde{\Phi} : \left]0, \infty\right[ \to \left]0, \infty\right[$ denote a non-increasing function. Since $\widetilde{\Phi}$ is non-increasing by assumption, we have
    \begin{equation*}
        \bbp(|\overline{X}_0 - f^d_k(Z_{-k}, \ldots, Z_k)|_1 > \varepsilon) 
        \leq 1 
        = \widetilde{\Phi}(\varepsilon) \cdot \tfrac{1}{\widetilde{\Phi}(\varepsilon)}
        \leq \widetilde{\Phi}(\varepsilon) \cdot \tfrac{1}{\lim_{x\to\infty}\widetilde{\Phi}(x)}.
    \end{equation*}
    Note that we can always choose $\widetilde{\Phi}$ such that 
    \[
        \lim_{x\to\infty}\widetilde{\Phi}(x) > 0
    \]
    by defining $\widetilde{\Phi}(x) := \Phi(\tfrac{x}{d})+1$. Then, even if $\lim_{x\to\infty}\Phi(x) = 0$, this yields $\lim_{x\to\infty}\widetilde{\Phi}(x) =1$, i.e., $\lim_{x\to\infty}\widetilde{\Phi}(x) \geq 1$ in general.

    All in all, from our previous considerations we can conclude that $(\overline{X}_t)_{t\in\bbz}$ is $\bbp$-NED with approximating constants $(\widetilde{a}_k)_{k\in\bbn_0}$ defined by
    \begin{equation*}
        \widetilde{a}_k := 
        \begin{cases}
            \sum^{d-1}_{j=0} a_{k-j} &\text{if } k \geq d-1, \\
            1/\lim_{x\to\infty}\widetilde{\Phi}(x) &\text{if } k < d-1, 
        \end{cases}
    \end{equation*}
    and non-increasing function $\widetilde{\Phi}(x) := \Phi(\tfrac{x}{d})+1$. Note that the sequence $(\widetilde{a}_k)_{k\in\bbn_0}$ has the same convergence rate as $(a_k)_{k\in\bbn_0}$.
\end{proof}

\section{A Law of Large Numbers and an Invariance Principle for U-Statistics of Dependent Series}
\label{section: asymptotics}

\citet{deh_vog_wen_wie_17} have established a functional U-statistic limit theorem for $\bbp$-NED time series. Since invariance principles are more general than central limit theorems, we would directly obtain the asymptotic distribution of our estimator by application of \citet[Theorem~2.5]{deh_vog_wen_wie_17}. In fact, we will not apply Theorem~2.5 directly, but a version for bounded kernels. This version has the advantage that it requires a minimum convergence rate on the respective coefficients. 

The early literature on invariance principles for U-statistics of weakly dependent processes includes, among others, \cite{deh_denk_phi_84, wooldridgewhite, babbel89}. More recent works are given, e.g., by \cite{wendler2012, borisov2015, dobler2022}.

To fix notation, we briefly recall the notion of a U-statistic. Let $h : \bbr^{m \times d} \to \bbr$ be a measurable, symmetric function of order $m$, that is, $h(x_1, \dots, x_m) = h(\sigma(x_1), \dots, \sigma(x_m))$ for all $(x_1, \dots, x_m)^\top\in\bbr^{m \times d}$ and permutations $\sigma$ of $\{1, \dots, m\}$. Let $(X_t)$ be a $d$-dimensional stationary stochastic process. The statistic
\[
    U_n = U_n(h) = \binom{n}{m}^{-1} \sum_{1\leq i_1 < \dots < i_m \leq n} h(X_{i_1}, \dots, X_{i_m})
\]
is called a \emph{U-statistic} of order $m$. We refer to $h$ as the \emph{kernel} of $U_n$. For a general background on U-statistics, we refer the reader, e.g., to \citet{lee_90}. In the present work, we only consider second-order U-statistics.

Let $X$ and $Y$ be independent copies of $X_0$. An essential tool for deriving the asymptotic properties of a U-statistic is the so-called Hoeffding decomposition, which allows to decompose the sequential second-order U-process as
\begin{equation}
    \label{eq: Hoeffding decomposition}
     U_n(h) =  U + \frac{2}{n} \sum^{n}_{i=1} h_1(X_i) + \frac{2}{n(n-1)} \sum_{1\leq i < j \leq n} h_2(X_i,X_j)
\end{equation}
with $U= \bbe\, h(X,Y),\, h_1(x) = \bbe h(x,Y)-U$ and $h_2(x,y) = h(x,y) - h_1(x) - h_1(y) - U$. 

For convenience and ease of reference, we state Assumption~2.4 of \citet{deh_vog_wen_wie_17}, as well as modified versions of  Assumptions~2.2 and 2.3 from the same article before discussing the limit theorems.

\begin{assumption}
    \label{assumption 2.2}
    The process $(X_t)$ is $\bbp$-NED on an absolutely regular sequence $(Z_t)$ and
    \begin{equation*}
        a_k \Phi(k^{-6}) = \mathcal{O}(k^{-6}) \qquad \text{as well as} \qquad \sum^\infty_{k=1} k \beta_k< \infty.
    \end{equation*}
\end{assumption}
\begin{assumption}
    \label{assumption 2.3}
    The kernel $h$ is bounded, i.e., there is a constant $0<M<\infty$ such that $|h(x,y)|\leq M$ for all $x$ and $y$.
\end{assumption}

The difference compared to the original is that here we let $\delta$ tend to infinity. This way, we can allow for a rather slow decay of the short-range dependence coefficients as a trade-off with rather strict conditions on the kernel $h$. Note, however, that we still impose the boundedness on the kernel and not on the sequence $(X_t)$ itself.

The next assumption is known as the \emph{variation condition}. It can be understood as a sort of Lipschitz continuity of the kernel with respect to the marginal distribution of $Y_0$ (see \citealp{deh_vog_wen_wie_17}).

\begin{assumption}[Assumption~2.4 of \citealp{deh_vog_wen_wie_17}]
\label{assumption 2.4}
    There are constants $L,\varepsilon_0>0$ such that for all $\varepsilon\in(0,\varepsilon_0)$
    \[
        \bbe\brackets{\sup_{|u-U|, |v-V|\leq\varepsilon} |h(u,v) - h(U,V)|}^2 \leq L \varepsilon,
    \]
    where $U$ and $V$ are independent copies of $X_0$ and $h$ denotes the kernel of the U-statistic.
\end{assumption}

The statistic $U_n$ is not necessarily unbiased for dependent processes $(X_t)$ in the sense that $\bbe\, U_n$ is not necessarily equal to $U$. However, under Assumptions~\ref{assumption 2.2}, \ref{assumption 2.3} and \ref{assumption 2.4} it is strongly consistent for $U$ as it satisfies the following strong law of large numbers.

\begin{theorem}
    \label{theorem: SLLN}
    Under Assumptions~\ref{assumption 2.2}, \ref{assumption 2.3} and \ref{assumption 2.4}, we have
    \[
        U_n \overset{\text{a.s.}}{\longrightarrow} U \quad \text{as $n\to\infty$}.
    \]
\end{theorem}

\begin{proof}
    The proof relies on the Hoeffding decomposition~\eqref{eq: Hoeffding decomposition}. 
    Lemma~\ref{lemma: A.2} implies that the sequence $(h_1(X_t))_{t\in\bbn}$ appearing in \eqref{eq: Hoeffding decomposition} is $L_2$-NED with approximating constants $a_{k,2} = \mathcal{O}(k^{-3})$. Therefore, we may apply \citet[Theorem~20.20~(i)]{davidson} obtaining that the second summand in \eqref{eq: Hoeffding decomposition} converges almoste surely to zero, that is, 
    \[
        \frac{2}{n} \sum^n_{i=1} h_1(X_i) \overset{\text{a.s.}}{\longrightarrow} 2\, \bbe (h_1(X_i)) = 0 \quad \text{as $n\to\infty$}.
    \]
    For the third summand, Lemma~\ref{lemma: D.6} implies that there is a constant $C$ such that 
    \[
        \left|\frac{2}{n(n-1)} \sum_{1\leq i<j\leq n} h_2(X_i, X_j)\right| \leq C n^{-3/4} \log^2(n) \overset{\text{a.s.}}{\longrightarrow} 0 \quad \text{as $n\to\infty$},
    \]
    which proves the desired result. 
\end{proof}

Now, we state the modified version of \citet[Theorem~2.5]{deh_vog_wen_wie_17}. The proof is provided in Appendix
\ref{appendix proof FCLT}.

\begin{theorem}
    \label{theorem: functional CLT}
    Under Assumptions~\ref{assumption 2.2}, \ref{assumption 2.3} and \ref{assumption 2.4}, we have
    \begin{equation*}
        \brackets{\frac{\lfloor ns\rfloor}{\sqrt{n}}(U_{\lfloor ns\rfloor}(h)-U)}_{s\in[0,1]} \overset{d}{\longrightarrow} 2\sigma W \quad \text{as $n\to\infty$}
    \end{equation*}
    in the Skorokhod space $D[0,1]$, the space of all right-continuous functions with left limits of $[0,1]$, where $W$ denotes a standard Brownian motion and $\lfloor a\rfloor$ is the floor function which returns the greatest integer less or equal to $a\in\bbr$. The long-run variance is given by 
    \begin{equation*}
        \sigma^2= \Var(h_1(X_0)) + 2 \sum^\infty_{k=1} \Cov(h_1(X_0), h_1(X_k)),
    \end{equation*}
    where $h_1(x) = \bbe\, h(x,X)$ and $X$ is an independent copy of $X_0$.
\end{theorem}

\section{Limit Theorems for the Symbolic Correlation Integral}\label{section: SCI asymptotic}

We want to apply Theorems~\ref{theorem: SLLN} and~\ref{theorem: functional CLT} to our statistic $S_n^d$.
By Proposition~\ref{proposition: heredity P-NED}, $(\overline{X}_t)$ inherits the $\bbp$-NED property from $(X_t)$ in such a way that the convergence rate of the approximating constants is unchanged. 
Assumption~\ref{assumption 2.3} is a direct consequence of the fact that our kernel $h$ is given by an indicator function. Therefore, it remains to show that our kernel also satisfies Assumption~\ref{assumption 2.4}. However, this is in general not the case as the following counterexample shows: \smallskip 

    Suppose $d=2$. Let $U, V$ denote two independent random variables with the same distribution as $\overline{X}_0 = (X_0, X_1)^\top$. Note that the absolute difference of two indicator functions is equal to either zero or one, and the same holds true for the supremum of such an absolute difference. For the remaining of the example, if not indicated otherwise, we always take the supremum with regard to $u,v \in \bbr^2$, such that $|u-U|_1\leq \varepsilon$ and $|v-V|_1 \leq \varepsilon$. We employ the concept of the \emph{minimal spread} of a vector, which has been introduced by \cite{schn_sil_mar}.
\begin{definition}
    The \emph{minimal spread} of a vector $x=(x^{(1)}, \dots, x^{(d)})^\prime \in \bbr^d$ is defined as 
    \[
        \ms(x) := \min\{|x^{(j)}-x^{(k)}| : 1 \leq j < k \leq d\}.
    \]
\end{definition}
    
With this definition, it follows
    \begin{align*}
        &\bbe\bigl(\sup |\indicator{\Pi(u)=\Pi(v)} - \indicator{\Pi(U)=\Pi(V)}|\bigr)^2 \\
        &\hspace{20mm} \geq \bbe\bigl(\sup |\indicator{\Pi(u)=\Pi(v)} - \indicator{\Pi(U)=\Pi(V)}|\bigr) \\
        &\hspace{20mm} = \int_{\{\ms(U), \ms(V) \leq 2\varepsilon\}} \sup |\indicator{\Pi(u)=\Pi(v)} - \indicator{\Pi(U)=\Pi(V)}| d\bbp \\
        &\hspace{20mm} \hspace{10mm} + 2\int_{\{\ms(U)\leq 2\varepsilon,\ \ms(V) > 2\varepsilon\}} \sup |\indicator{\Pi(u)=\Pi(v)} - \indicator{\Pi(U)=\Pi(V)}| d\bbp \\
        &\hspace{20mm} \hspace{10mm} + \int_{\{\ms(U), \ms(V) > 2\varepsilon\}} \sup |\indicator{\Pi(u)=\Pi(v)} - \indicator{\Pi(U)=\Pi(V)}| d\bbp \\
        &\hspace{20mm} \geq \int_{\{\ms(U)\leq 2\varepsilon,\ \ms(V) > 2\varepsilon\}} \sup |\indicator{\Pi(u)=\Pi(v)} - \indicator{\Pi(U)=\Pi(V)}| d\bbp. 
    \end{align*}
    The condition $|v-V|_1 \leq \varepsilon$ implies $|v^{(j)}-V^{(j)}|\leq \varepsilon$ for all $j \in\{1, 2\}$. Since $\ms(V) > 2\varepsilon$, this yields that the OPs of $v$ and $V$ coincide, that is, $\Pi(v) = \Pi(V)$. Therefore,
    \begin{align}
        &\int_{\{\ms(U)\leq 2\varepsilon,\ \ms(V) > 2\varepsilon\}} \sup |\indicator{\Pi(u)=\Pi(v)} - \indicator{\Pi(U)=\Pi(V)}|\, d\bbp  \nonumber\\
        &\hspace{20mm} = \int_{\{\ms(U)\leq 2\varepsilon,\ \ms(V) > 2\varepsilon\}} \sup_{|u-U|_1\leq \varepsilon} \indicator{\Pi(u)\neq\Pi(U)}\, d\bbp \nonumber \\
        &\hspace{20mm} = \int_{\{\ms(U)\leq 2\varepsilon\}} \int_{\{\ms(V) > 2\varepsilon\}\}} \sup_{|u-U|_1\leq \varepsilon} \indicator{\Pi(u)\neq\Pi(U)}\, d\bbp_{V}\, d\bbp_{U} \nonumber \\
        &\hspace{20mm} = \bbp(\ms(V) > 2\varepsilon) \cdot \int_{\{\ms(U)\leq 2\varepsilon\}} \sup_{|u-U|_1\leq \varepsilon} \indicator{\Pi(u)\neq\Pi(U)}\, d\bbp_{U} \\
        &\hspace{20mm} \geq \bbp(\ms(V) > 2\varepsilon) \cdot \int_{\{\ms(U)\leq \varepsilon\}} \sup_{|u-U|_1\leq \varepsilon} \indicator{\Pi(u)\neq\Pi(U)}\, d\bbp_{U}\label{eq: kernel assump example1 2},
    \end{align}
    where we have used the assumption that $U$ and $V$ are independent.
    Considering the integral in \eqref{eq: kernel assump example1 2}, the OPs of $u$ and $U$ do not coincide if and only if either $U_1 < U_2$ and $u_1 > u_2$, or $U_1 > U_2$ and $u_1 < u_2$. Suppose that $U_1 < U_2$ and set $u_1 = U_1 + \tfrac{\varepsilon}{2}$ and $u_2 = U_2 - \tfrac{\varepsilon}{2}$. Since $\ms(U) < \varepsilon$, it follows that $U_1-U_2\in\left]-\varepsilon,0\right[$ and hence, $u_1 > u_2$. Moreover, $|u-U|_1 = |u_1-U_1| + |u_2-U_2| = \tfrac{\varepsilon}{2} + \tfrac{\varepsilon}{2} = \varepsilon$. In case of $U_1 > U_2$ we proceed analogously by setting $u_1 = U_1 - \tfrac{\varepsilon}{2}$ and $u_2 = U_2 + \tfrac{\varepsilon}{2}$. Consequently, there is always a $u$ such that the supremum equals 1, and therefore,
    \begin{align*}
        \bbp(\ms(V) > 2\varepsilon) \cdot \int_{\{\ms(U)\leq \varepsilon\}} \sup_{|u-U|_1\leq \varepsilon} \indicator{\Pi(u)\neq\Pi(U)} d\bbp_{U}
        &= \bbp(\ms(V) > 2\varepsilon) \cdot \bbp(\ms(U) \leq \varepsilon) \\
        &= \bbp(|X_0-X_1| > 2\varepsilon) \cdot \bbp(|X_0-X_1| \leq \varepsilon).
    \end{align*}

    Now consider the cdf 
    \begin{equation}
    \label{eq: counterexample cdf}
        F_{X_0-X_1}(z) = \begin{cases}
            0 &\text{ if } z \leq -1, \\
            \tfrac{1}{2} - \tfrac{\sqrt{-z}}{2} &\text{ if } -1 < z < 0, \\
            \tfrac{1}{2} + \tfrac{\sqrt{z}}{2} &\text{ if } 0 \leq z < 1, \\
            1 &\text{ if } z \geq 1.
        \end{cases}
    \end{equation}
    This is a distribution symmetric at 0, so in particular $\bbp(-\delta \leq X_0-X_1 \leq \delta) = \sqrt{\delta}$
    for every $\delta>0$. 
    With this it follows
    \begin{equation*}
        \bbp(|X_0-X_1| > 2\varepsilon) \cdot \bbp(|X_0-X_1| \leq \varepsilon) 
        = (1-\sqrt{2\varepsilon})\sqrt{\varepsilon} = (\tfrac{1}{\sqrt{\varepsilon}}-\sqrt{2})\,\varepsilon.
    \end{equation*}
    Since $(\tfrac{1}{\sqrt{\varepsilon}}-\sqrt{2}) \to \infty$ as $\varepsilon \to 0$, there are no constants $L, \varepsilon_0 >0$ such that for all $\varepsilon \in \left]0, \varepsilon_0\right[$ it holds $(\tfrac{1}{\sqrt{\varepsilon}}-\sqrt{2})\,\varepsilon \leq L \varepsilon$ with $L$ independent of $\varepsilon$. Consequently, there are no constants $L, \varepsilon_0 >0$ such that for all $\varepsilon \in \left]0, \varepsilon_0\right[$
    \[
        \bbe\bigl(\sup |\indicator{\Pi(u)=\Pi(v)} - \indicator{\Pi(U)=\Pi(V)}|\bigr)^2 \leq L \varepsilon,
    \]
    and thus, Assumption~\ref{assumption 2.4} is not satisfied.

\begin{remark}
    A priori it is not clear whether random variables $X_0, X_1$ with $X_0 \overset{D}{=} X_1$ exist such that $X_0 - X_1$ has the cdf considered in \eqref{eq: counterexample cdf}. 
    We construct this as follows: First, let 
    \[
    f(x):= \frac{1}{2\sqrt{x}} 1_{\left]0,1\right[} (x)
    \]
    be a one-dimensional density function. We write $\mu:=\int f \ d\lambda^1$, where $\lambda^1$ denotes the one-dimensional Lebesgue measure and consider 
    \[
    \bbp_{(X_0,X_1)}:= \frac{1}{2} \mu \otimes \delta_0 +\frac{1}{2} \delta_0 \otimes \mu  
    \]
    Here $\delta_0$ is the Dirac measure in zero (on $\bbr$).
    We can easily construct a stationary time series out of this by setting (for $t\in\bbz$)
    \[
    X_{2t}:=X_0 \quad \text{ and } \quad X_{2t+1}:=X_1.
    \]
    Then, the one-dimensional distributions are given by ($t\in\bbz)$
    \[
    \bbp_{X_t} = \frac{1}{2} \delta_0 + \frac{1}{2} \mu.
    \]
    Now, let us compute the cdf of $X_0 - X_1$. First of all, note that $X_0 - X_1 \in \left]-1,1\right[$, since $X_0, X_1 \in \left]0,1\right[$, so let $-1 \leq z \leq 1$. By definition, $X_0$ contributes probability mass on $\left]0,1\right[$ to $X_0-X_1$ if and only if $X_1=0$, and vice versa. By linearity of the integral and Fubini's theorem, we get
    \begin{align*}
        \bbp(X_0-X_1 \leq z) &= \bbp(X_0-X_1\in \left]-\infty,z\right]) \\
        &= \bbp\bigl( (\{X_1=0\}\cap \{ X_0-X_1\in \left]-\infty,z\right]\}) \cup  (\{X_0=0\}\cap \{ X_0-X_1\in \left]-\infty,z\right]\})  \bigr) \\
        &= \bbp\bigl( (\{X_1=0\}\cap \{ X_0\in \left]-\infty,z\right]\}) \cup  (\{X_0=0\}\cap \{-X_1\in \left]-\infty,z\right]\})  \bigr) \\
        &= \frac{1}{2} \int_{\left]-\infty, z\right]} \frac{1}{2\sqrt{x_0}} 1_{\left]0,1\right[}(x_0) \ d\lambda^1(x_0)
        + \frac{1}{2} \int_{\left[-z, \infty\right[} \frac{1}{2\sqrt{x_1}} 1_{\left]0,1\right[}(x_1) \ d\lambda^1(x_1).
    \end{align*}
    Considering the first integral, $x_0 \leq z$ and $0 < x_0 < 1$ are equivalent to $0 < x_0 \leq z$ and $0 < z < 1$. The constraints second integral is slightly more involved. There, we have to distinguish the cases $z \in \left]0,1\right[$ and $z \in \left]-1,0\right[$. Suppose $0 < x_1 < 1$ and $-x_1 \leq z$, where the latter is equivalent to $x_1 \geq -z$. If $z \in \left]0,1\right[$, then $x_1 \geq -z$ holds for all $x_1$. If instead $z \in \left]-1,0\right]$, then $-z < x_1 < 1$ has to hold. Therefore, it follows that
    \begin{align*}
        \bbp(X_0-X_1 \leq z) 
        &= \int^z_0 \frac{1}{4\sqrt{x_0}} 1_{\left]0,1\right[}(z) \ dx_0
        + \int^1_0 \frac{1}{4\sqrt{x_1}} 1_{\left]0,1\right[}(z) \ dx_1 
        + \int^1_{-z} \frac{1}{4\sqrt{x_1}} 1_{\left]-1,0\right]}(z) \ dx_1 \\
        &= \biggl[\frac{\sqrt{x_0}}{2}\biggr]^z_0 \cdot 1_{\left]0,1\right[}(z) 
        + \biggl[\frac{\sqrt{x_1}}{2}\biggr]^1_0 \cdot 1_{\left]0,1\right[}(z) 
        + \biggl[\frac{\sqrt{x_1}}{2}\biggr]^1_{-z} \cdot 1_{\left]-1,0\right]}(z) \\
        &= \biggl(\frac{\sqrt{z}}{2} + \frac{1}{2}\biggr) \cdot 1_{\left]0,1\right[}(z) 
        + \biggl(\frac{1}{2} - \frac{\sqrt{-z}}{2}\biggr) \cdot 1_{\left]-1,0\right]}(z),
    \end{align*}
    which is the required cdf.
\end{remark}

For this reason, we impose an additional assumption which implies Assumption~\ref{assumption 2.4} to be true as a consequence.

\begin{assumption}
    \label{assumption 2.4 alternative}
    There are constants $L, \varepsilon_0$ such that for all $\varepsilon\in (0,\varepsilon_0)$
    \[
        \bbp(\ms(Y_0)\leq 2\varepsilon) \leq L \varepsilon.
    \]
\end{assumption}

Note that the distribution considered in the example above in fact does not satisfy Assumption~\ref{assumption 2.4 alternative}.
Let us mention that this is a local Lipschitz condition at zero of the distribution function of the positive random variable $\ms(Y_0)$. The intuition behind this concept is that very small gaps between the values of the original data vector occur only with very small probability. This is a natural assumption, since even under measurement errors or small noise, we still should be able to measure the up-and-down behavior of the data sets correctly. Mathematically, this assumption is not restrictive: Imagine that the distribution of $\ms(Y_0)$ admits a continuous density function. In this case this function is automatically locally bounded. This yields the desired local Lipschitz condition of the distribution function. 

If the observations' underlying distribution is not assumed to be continuous on the other hand, then the occurrence of ties (i.e., equal values) becomes very likely. In this case, it is possible that the minimal spread is zero with positive probability and hence, Assumption~\ref{assumption 2.4 alternative} is not satisfied. It remains an open question whether there is a similarly natural assumption which guarantees the validity of Assumption~\ref{assumption 2.4} for discretely distributed processes. Let us mention, however, that OPs as defined in Definition~\ref{defOP} are not suitable either then, because they do not account for the information provided by the constant movement of tied values. In this case, the use of so-called generalized OPs is more reasonable, see \citet{schn_fis_22, wei_schn_23} for more details.

\begin{lemma}
    If $h : \bbr^d \times \bbr^d \rightarrow \{0,1\}$ is defined by $h(x,y) = \indicator{\Pi(x)=\Pi(y)}$, then Assumption~\ref{assumption 2.4 alternative} implies Assumption~\ref{assumption 2.4}.
\end{lemma}

\begin{proof}
    Let $U$ and $V$ be independent with the same distribution as $X_0$ and let $\varepsilon\in(0,\varepsilon_0)$. Throughout the proof, we always take the supremum with regard to $u,v \in \bbr^2$, such that $|u-U|_1\leq \varepsilon$ and $|v-V|_1 \leq \varepsilon$. Observe that
    \[
        \sup |\indicator{\Pi(u)=\Pi(v)} - \indicator{\Pi(U)=\Pi(V)}|^2 \leq \sup \indicator{\Pi(u) \neq \Pi(U)} + \indicator{\Pi(v) \neq \Pi(V)}.
    \]
    If $\Pi(u) \neq \Pi(U)$, then there is at least one pair $i \neq j$ such that the ordering between $U_i$ and $U_j$ is different from that between $u_i$ and $u_j$. Without loss of generality, assume $U_i>U_j$ and $u_i < u_j$. Then,
    \begin{align*}
        |U_i-U_j| = U_i - U_j = (U_i - u_i) + (u_i - u_j) + (u_j-U_j) \leq |U_i - u_i| + |u_j-U_j|.
    \end{align*}
    Now, $|u-U|_1\leq \varepsilon$ implies $|U_i - U_j| \leq 2 \varepsilon$ and hence, $\ms(U)\leq 2\varepsilon$. The same reasoning applies to the other indicator function. We thus get 
    \[
        \sup |\indicator{\Pi(u)=\Pi(v)} - \indicator{\Pi(U)=\Pi(V)}|^2 \leq \indicator{\ms(U)\leq 2\varepsilon} + \indicator{\ms(V)\leq 2\varepsilon}.
    \]
    Taking expectations on both sides, we obtain
    \[
        \bbe\bigl(\sup |\indicator{\Pi(u)=\Pi(v)} - \indicator{\Pi(U)=\Pi(V)}|\bigr)^2 \leq \bbp(\ms(U)\leq 2\varepsilon) + \bbp(\ms(V)\leq 2\varepsilon) \leq 2L\varepsilon,
    \]
    which is the desired result.
\end{proof} 

We verify the strong consistency of $S_n^d$ for $S^d$ under our weak dependence assumptions. This follows directly from Theorem~\ref{theorem: SLLN} and 
\[
    S^d = \sum_{\pi \in S_d} \bbp(\Pi(\overline{X}_0)=\pi)^2 = \sum_{\pi \in S_d} \bbp(\Pi(X)=\pi) \cdot \bbp(\Pi(Y)=\pi) = \bbp(\Pi(X)=\Pi(Y)) = \bbe\, h(X,Y),
\]
where $X$ and $Y$ denote independent copies of $\overline{X}_0$ and the first equality is given by Equation~(4) of \citet{schn_sil_mar}.

\begin{theorem}
    \label{theorem: consistency}
    Let $(X_t)$ be $\bbp$-NED on an absolutely regular process with mixing coefficients $(\beta_k)_{k\in\bbn_0}$, and suppose that 
    \begin{equation*}
        a_k \Phi(k^{-6}) = \mathcal{O}(k^{-6}) \qquad \text{and} \qquad \sum_{k=1}^\infty k \beta_k < \infty.
    \end{equation*}
    Moreover, suppose that Assumption~\ref{assumption 2.4 alternative} is satisfied. Then,
    \[
        S_n^d \overset{\text{a.s.}}{\longrightarrow} S^d \quad \text{as $n\to\infty$}.
    \]
\end{theorem}

Application of Theorem~\ref{theorem: functional CLT} immediately yields the following result:

\begin{theorem}
    \label{theorem: asymptotic distr}
    Under the assumptions of Theorem~\ref{theorem: consistency} it follows that
    \begin{equation*}
        \brackets{\frac{\lfloor ns\rfloor}{\sqrt{n}}(S^d_{\lfloor ns\rfloor}-S^d)}_{s\in[0,1]} \overset{d}{\longrightarrow} 2\sigma W \quad \text{as $n\to\infty$}
    \end{equation*}
    in the Skorokhod space $D[0,1]$, where $W$ denotes a standard Brownian motion
    and the long-run variance is given by 
    \begin{equation}
        \label{eq: long-run variance}
        \sigma^2 = \Var(h_1(\overline{X}_0)) + 2\sum^\infty_{k=1} \Cov(h_1(\overline{X}_0), h_1(\overline{X}_k)),
    \end{equation}
    with $h_1(x) = \bbe\, h(X, x)$ and $X$ being an independent copy of $\overline{X}_0$.
\end{theorem}

The long-run variance $\sigma^2$ is of the same form as in the limit theorem derived for $1$-approximating functionals by \cite{schn_sil_mar}. Therefore, \cite[Proposition~4.6]{schn_sil_mar} applies, which states that $\Var(h_1(\overline{X}_0))=0$ if the OPs are uniformly distributed and hence, the limit variance $\sigma^2$ vanishes in this case. 
Let us discuss the other direction, i.e., whether the uniform OP distribution is the only instance which leads to $\Var(h_1(\overline{X}_0))=0$. Note that it is not possible to make a similar statement regarding $\sigma^2$ as it might still happen that $2 \sum^\infty_{k=1} \Cov(h_1(\overline{X}_0), h_1(\overline{X}_k) = - \Var(h_1(\overline{X}_0)) < 0$. 

From the proof of \cite[Proposition~4.6]{schn_sil_mar} we know that $\Var(h_1(\overline{X}_0))=0$ if and only if $\sum_{\pi\in S_d} p_\pi^3 = \left(\sum_{\pi\in S_d} p_\pi^2\right)^2$. 
Cauchy-Schwarz inequality gives
\[
    \left(\sum_{\pi\in S_d} p_\pi^2\right)^2 
    = \left(\sum_{\pi\in S_d} p_\pi^{3/2} \, p_\pi^{1/2}\right)^2
    \leq \left(\sum_{\pi\in S_d} p_\pi^3\right) \left(\sum_{\pi\in S_d} p_\pi\right) 
    = \sum_{\pi\in S_d} p_\pi^3
\]
with equality if and only if $p_\pi^{3/2}$ and $p_\pi^{1/2}$ are linearly dependent, i.e., there is a constant $\lambda\in \bbr$ such that $p_\pi^{3/2} = \lambda\, p_\pi^{1/2}$ for all $\pi \in S_d$. If $p_\pi>0$, this is equivalent to $p_\pi = \lambda$. Hence, $p_\pi=\tfrac{1}{d!}$ for all $\pi\in S_d$ if all OP probabilities are (strictly) positive, but more generally we have that $\Var(h_1(\overline{X}_0))=0$ if and only if $p_\pi=\tfrac{1}{K}$ for all positive OP probabilities, where $K$ denotes the number of OPs with positive probability.

\section{Estimating the Long-run Variance}\label{section: HAC}

Even if the distribution of the whole process $(X_t)$ is known, it is hardly feasible to determine the long-run variance from \eqref{eq: long-run variance} explicitly. Therefore, a consistent estimator $\hat{\sigma}_n^2 \overset{d}{\rightarrow} \sigma^2$ is desired. 
This would allow to compute asymptotic confidence intervals. Here, we resort to the approach proposed by \cite{deh_vog_wen_wie_17} which is based upon a combination of the HAC (heteroscedastic and autocorrelation consistent) kernel estimator by \cite{dejongdavidson} with an empirical version of the Hoeffding decomposition. 

We define the empirical version $\hat{h}_1$ of $h_1$ by
\[
    \hat{h}_1(x) = \frac{1}{n} \sum^n_{i=1} h(\overline{X}_i,x) - \frac{1}{n^2} \sum^n_{i,j=1} h(\overline{X}_i, \overline{X}_j)
\]
and the empirical covariance for lag $r$ by $\hat{\gamma}(r) = \frac{1}{n} \sum^{n-r}_{i=1} \hat{h}_1(\overline{X}_i) \hat{h}_1(\overline{X}_{i+r})$. \cite{deh_vog_wen_wie_17} proposed to estimate $\sigma^2$ by
\begin{equation*}
    \hat{\sigma}^2_n = \hat{\gamma}(0) + 2 \sum^{n-1}_{r=1} \kappa(\tfrac{r}{b_n})\,  \hat{\gamma}(r),
\end{equation*}
where $\kappa$ denotes a weight function (or HAC kernel function) and $b_n$ a bandwidth depending on $n$. Choosing an appropriate kernel and bandwith, the consistency of the variance estimator follows directly from a version of \cite[Theorem~2.7]{deh_vog_wen_wie_17} adjusted for bounded kernels.

We state the regularity conditions on the kernel and bandwidth before giving the consistency result.

\begin{assumption}
    \label{assumption long-run variance}
    The HAC kernel function $\kappa : \left[0,\infty\right[ \rightarrow [-1,1]$ satisfies the following conditions:
    \begin{itemize}
        \item $\kappa$ is continuous at $0$ and all but a finite number of points,
        \item $\kappa(0)=1$, 
        \item and $\int^\infty_0 \abs{\int^\infty_0 \kappa(t) \cos(xt)\, dt}\, dx < \infty$.
    \end{itemize}
    Furthermore, the bandwidth $b_n$ satisfies $b_n \rightarrow \infty$ as $n \to \infty$ and $b_n/\sqrt{n} \to 0$.
\end{assumption}

\begin{theorem}
    \label{theorem: consistency result}
    Under Assumptions~\ref{assumption 2.2}, \ref{assumption 2.3}, \ref{assumption 2.4} and \ref{assumption long-run variance}, we have $\hat{\sigma}_n^2 \overset{\bbp}{\rightarrow} \sigma^2$ as $n\to\infty$, where $\sigma^2$ is as in Theorem~\ref{theorem: functional CLT}.
\end{theorem}

The proof of Theorem~\ref{theorem: consistency result} is provided in Appendix~\ref{appendix consistency result}.
Now, as a direct consequence of Theorem~\ref{theorem: consistency result} we obtain the following result.

\begin{theorem}
    \label{theorem: long-run variance}
    Under the assumptions of Theorem~\ref{theorem: asymptotic distr} and Assumption~\ref{assumption long-run variance}, we have that $\hat{\sigma}^2_n \overset{\bbp}{\to}\sigma^2$ as $n\to\infty$, i.e., $\hat{\sigma}^2_n$ is a consistent estimator of $\sigma^2$.
\end{theorem}

\section{Application of $S_n^d$ to change-point detection}

The functional limit theory established in Sections~\ref{section: asymptotics}--\ref{section: HAC} provides the theoretical basis for using the symbolic correlation integral, $S_n^d$, to detect change-points in a univariate time series under $\mathbb{P}$-near epoch dependence. In particular, the sequential weak convergence derived in Theorem~\ref{theorem: asymptotic distr}, together with the consistent estimation of the corresponding long-run variance obtained in Section~\ref{section: HAC}, allows us to construct a CUSUM-type test for the null hypothesis that the symbolic correlation integral remains constant over the observation period.

Our approach follows the general change-point methodology for U-statistics developed by \citet{deh_vog_wen_wie_17}, who use a sequential U-statistic process to test for changes in Kendall's tau under $\mathbb{P}$-NED dependence. Since $S_n^d$ is itself a second-order U-statistic, the
same general principle can be adapted to the present OP setting. However, the interpretation of our resulting test is different, rather than detecting changes in the dependence between two components of a bivariate process, the proposed procedure detects changes in the ordinal
dynamics of a single time series, as summarized by its symbolic correlation integral.

More precisely, a change-point in $S^d$ reflects a change in the recurrence structure of OPs and, consequently, in the distribution of OPs generated by the underlying time series. This leads naturally to a CUSUM statistic based on the discrepancy between the $S_n^d$ computed from an initial subsample and the $S_n^d$ computed from the full sample. Under the null hypothesis of no change-point, the sequential invariance principle established above yields a Brownian-bridge limit for the properly standardized CUSUM process. If the null hypothesis is rejected and a single abrupt change is assumed, the same CUSUM process can also be used to estimate the location of the change-point by the time index at which its absolute value attains its maximum.

We are interested in testing the null hypothesis that the symbolic correlation integral remains
constant over the observation period. Under the null hypothesis, the process $(X_t)$ is assumed to satisfy the stationarity and $\mathbb{P}$-NED conditions imposed in Theorem~\ref{theorem: asymptotic distr}. Thus,
\[
H_0:
\quad
S^d \text{ remains constant over time}.
\]
The alternative hypothesis allows for at least one time point at which the
underlying OP distribution, and consequently, the symbolic correlation integral changes.

\subsection{A CUSUM test based on the $S_n^d$}

The following theorem provides a statistical test for the null $H_0$.

\begin{theorem}
	\label{thm:SCI_CUSUM}
	Suppose that the assumptions of Theorem~\ref{theorem: asymptotic distr} and Assumption~\ref{assumption long-run variance} hold,
	and assume that	$\sigma^2>0$. Let $\widehat{\sigma}_n^2$ be the HAC estimator introduced in
	Section~\ref{section: HAC}. Define
	\begin{equation} \label{eq:SCIteststat}
		\widehat{T}^{\,d}_n :=
		\frac{1}{2\widehat{\sigma}_n}
		\max_{2\leq k\leq n-1}
		\frac{k}{\sqrt{n}}
		\left|
		S_k^d-S_n^d
		\right|.
	\end{equation}
	Then, under $H_0$,
	\begin{equation}
		\label{eq:SCItestlimit}
		\widehat{T}^{\,d}_n
		\xrightarrow{d}
		\sup_{0\leq s\leq1}
		|B(s)|,
	\end{equation}
	where $B$ is a standard Brownian bridge.
\end{theorem}

\begin{proof}
 Consider 
 \begin{equation}	\label{eq:CUSUMprocessSCI}
	\mathbb{C}_n(s)
	:=
	\frac{\lfloor ns\rfloor}{\sqrt{n}}
	\left(
	S_{\lfloor ns\rfloor}^d-S_n^d
	\right),
	\qquad 0\leq s\leq 1.
\end{equation}
which can be rewritten as
\begin{equation}
	\mathbb{C}_n(s)=\frac{\lfloor ns\rfloor}{\sqrt{n}}
	\left(S_{\lfloor ns\rfloor}^d-S^d\right) - 
	\frac{\lfloor ns\rfloor}{n}
	\sqrt{n}
	\left(
	S_n^d-S^d
	\right).
	\label{eq:CUSUMdecomposition}
\end{equation}
Since
\[
\sup_{0\leq s\leq1}
\left|
\frac{\lfloor ns\rfloor}{n}-s
\right|
\longrightarrow 0,
\]
Theorem~\ref{theorem: asymptotic distr} and the continuous mapping theorem applied to
 \eqref{eq:CUSUMdecomposition} yield
\begin{equation}
	\label{eq:SCIbridge}
	\bigl(
	\mathbb{C}_n(s)
	\bigr)_{s\in[0,1]}
	\xrightarrow{d}
	\bigl(
	2\sigma B(s)
	\bigr)_{s\in[0,1]},
\end{equation}
where
\[
B(s)
:=
W(s)-sW(1),
\qquad 0\leq s\leq1,
\]
is a standard Brownian bridge. By Theorem~\ref{theorem: long-run variance},
	\[
	\widehat{\sigma}_n^2
	\xrightarrow{\bbp}
	\sigma^2.
	\]
	Since $\sigma^2>0$, Slutsky's theorem gives
	\[
	\left(
	\frac{\mathbb{C}_n(s)}
	{2\widehat{\sigma}_n}
	\right)_{s\in[0,1]}
	\xrightarrow{d}
	\bigl(
	B(s)
	\bigr)_{s\in[0,1]}.
	\]
	Finally, since the Brownian bridge has almost surely continuous sample
	paths, the map
	\[
	x
	\mapsto
	\sup_{0\leq s\leq1}|x(s)|
	\]
	is almost surely continuous at the limiting process. The continuous
	mapping theorem therefore gives 	\begin{equation*}
		\widehat{T}^{\,d}_n
		\xrightarrow{d}
		\sup_{0\leq s\leq1}
		|B(s)|,
	\end{equation*}
    as desired.
\end{proof}
The distribution on the right-hand side of
\eqref{eq:SCItestlimit} is the Kolmogorov distribution. In particular,
\[
\bbp\left(
\sup_{0\leq s\leq1}|B(s)|\leq x
\right)
=
1-
2\sum_{j=1}^{\infty}
(-1)^{j-1}
\exp(-2j^2x^2),
\qquad x>0.
\]
Consequently, an asymptotic level-$\alpha$ test rejects $H_0$ whenever
\[
\widehat{T}^{\,d}_n
>
c_{1-\alpha},
\]
where $c_{1-\alpha}$ denotes the $(1-\alpha)$-quantile of the
Kolmogorov distribution.

It should be emphasized that the above result requires
$\sigma^2>0$. As discussed after Theorem~\ref{theorem: asymptotic distr}, the long-run variance
vanishes when the OPs are uniformly distributed. In that
degenerate situation the first-order Hoeffding projection does not
determine the asymptotic behavior of the $S_n^s$ and the normalization in
\eqref{eq:SCIteststat} is no longer appropriate. Hence, the CUSUM
procedure developed here concerns the non-degenerate case.

Moreover, following the usual CUSUM principle, the change-point time period  is defined as 
\begin{equation}
	\label{eq:khatSCI}
	\widehat{k}_n
	:=
	\underset{2\leq k\leq n-1}{\operatorname{arg\,max}}
	\;
	\frac{k}{\sqrt{n}}
	\left|
	S_k^d-S_n^d
	\right|,
\end{equation}
or, equivalently,
$$
\widehat{s}^*_n := \frac{\widehat{k}_n}{n}.
$$
The scaling by $\sqrt{n}$ does not affect the location of the maximum
and may therefore be omitted when computing $\widehat{k}_n$.

\subsection{Finite sample performance}

Although the statistic $\widehat{T}_n^d$ in \eqref{eq:SCIteststat} has the correct asymptotic null distribution, our Monte Carlo experiments reveal some size distortions for moderate sample sizes. These distortions can be attributed to the degenerate second-order term in the Hoeffding decomposition, which is asymptotically negligible but may still be relevant in finite samples. Indeed,
$$\frac{k}{\sqrt{n}} \left( S_k^d-S_n^d \right) =
\frac{2}{\sqrt{n}}
\left\{\sum_{i=1}^k h_1(\mathbf{X}_i) - \frac{k}{n} \sum_{i=1}^n h_1(\mathbf{X}_i) \right\} + o_P(1)$$
uniformly in $k$. This motivates the use of the linearized statistic
\begin{equation}
\widehat{T}_{n,\mathrm{lin}}^d
=
\frac{1}{\widehat{\sigma}_n\sqrt{n}}
\max_{2\leq k\leq n-1}
\left|
\sum_{i=1}^k \widehat{h}_1(\mathbf{X}_i)
-
\frac{k}{n}
\sum_{i=1}^n \widehat{h}_1(\mathbf{X}_i)
\right|.
\end{equation}

The original and linearized statistics are asymptotically equivalent, in the sense that
$$\widehat{T}_n^d-\widehat{T}_{n,\mathrm{lin}}^d \xrightarrow{\bbp}0,$$
and therefore both converge under $H_0$ to the same Kolmogorov limit,
$$
\widehat{T}_n^d,\, \widehat{T}_{n,\mathrm{lin}}^d \overset{d}{\longrightarrow} 
\sup_{0\leq s\leq 1}|B(s)|.
$$
The linearized version nevertheless removes the finite-sample contribution of the degenerate second-order component while retaining the first-order term that determines the asymptotic distribution. In our simulations, this substantially improves size accuracy for moderate $n$ as can be seen below, whereas the difference between both statistics becomes negligible for large samples.

We investigate the finite-sample performance of the original $S_n^d$-based CUSUM statistic, $\widehat{T}_n^d$, and its linearized counterpart, $\widehat{T}_{n,\mathrm{lin}}^d$, by means of Monte Carlo experiments. Throughout the simulations, the OP dimension is fixed at $d=3$.
For each data-generating process and sample size, $10\,000$ Monte Carlo replications are performed. We consider time-series lengths $T\in\{250, 500,1000,5000,10000\},$ corresponding to an effective number of OP vectors $n=T-d+1$. Rejection frequencies are computed at nominal significance levels
$\alpha\in\{0.10,0.05,0.01\}$ using the asymptotic critical values $1.224$, $1.358$, and $1.628$, respectively, from the distribution of $\sup_{0\leq s\leq1}|B(s)|$.

The long-run variance is estimated using the HAC estimator introduced in Section~\ref{section: HAC}, with bandwidth $b_n=\left\lfloor 2n^{1/3}\right\rfloor.$
The same long-run variance estimator and asymptotic critical values are used
for $\widehat{T}_n^d$ and $\widehat{T}_{n,\mathrm{lin}}^d$.

To investigate the finite-sample size of the tests, we generate stationary time series under the null hypothesis of no change-point. Three data-generating processes are considered.

First, the AR(1) process is given by $$X_t=0.5X_{t-1}+\varepsilon_t.$$

Second, we consider the MA(1) process
$$X_t=\varepsilon_t+0.5\varepsilon_{t-1}.$$

Finally, the nonlinear threshold autoregressive (TAR) process is defined as
$$
X_t=
\begin{cases}
	0.6X_{t-1}+\varepsilon_t, & X_{t-1}\leq0,\\
	-0.3X_{t-1}+\varepsilon_t, & X_{t-1}>0.
\end{cases}
$$

In all three cases, we will consider 5 types of innovations $\varepsilon_t$ that are independently generated from a standard normal distribution and a Student-$t$ distribution with degrees of freedom $\nu=1, 3, 5, 20$. The i.i.d.\ case is excluded because the corresponding $S_n^d$ is first-order degenerate.

Tables~\ref{tab:size_ar1}--\ref{tab:size_tar} report empirical rejection frequencies under the null for the AR(1), MA(1), and TAR designs. Each entry is reported as $T_n/T_{n,\mathrm{Lin}}$ at nominal significance levels $10\%$, $5\%$, and $1\%$. The strongly oversized values, i.e., where the simulated size is $>2\alpha$, are indicated in italics in the respective tables.

\begin{table}[!htbp]
\centering
\small
\setlength{\tabcolsep}{7pt}
\caption{Empirical size under the AR(1) null design. Entries are $T_n/T_{n,\mathrm{Lin}}$.}
\label{tab:size_ar1}
\begin{tabular}{ccccc}
\toprule
$T$ & Innovation & $\alpha=0.10$ & $\alpha=0.05$ & $\alpha=0.01$ \\
\midrule
250 & $N(0,1)$ & \textit{0.371} / 0.078 & \textit{0.286} / 0.033 & \textit{0.179} / 0.001 \\
 & $t_1$ & \textit{0.237} / 0.075 & \textit{0.178} / 0.029 & \textit{0.103} / 0.003 \\
 & $t_3$ & \textit{0.306} / 0.082 & \textit{0.234} / 0.030 & \textit{0.137} / 0.003 \\
 & $t_5$ & \textit{0.339} / 0.079 & \textit{0.260} / 0.033 & \textit{0.155} / 0.002 \\
 & $t_{20}$ & \textit{0.367} / 0.079 & \textit{0.283} / 0.031 & \textit{0.177} / 0.002 \\
\addlinespace[2pt]
500 & $N(0,1)$ & \textit{0.234} / 0.086 & \textit{0.169} / 0.039 & \textit{0.089} / 0.005 \\
 & $t_1$ & 0.180 / 0.081 & \textit{0.122} / 0.036 & \textit{0.058} / 0.004 \\
 & $t_3$ & \textit{0.202} / 0.086 & \textit{0.141} / 0.038 & \textit{0.072} / 0.004 \\
 & $t_5$ & \textit{0.221} / 0.084 & \textit{0.156} / 0.038 & \textit{0.082} / 0.005 \\
 & $t_{20}$ & \textit{0.235} / 0.086 & \textit{0.173} / 0.038 & \textit{0.091} / 0.005 \\
\addlinespace[2pt]
1000 & $N(0,1)$ & 0.167 / 0.091 & \textit{0.103} / 0.042 & \textit{0.039} / 0.006 \\
 & $t_1$ & 0.148 / 0.089 & 0.089 / 0.043 & \textit{0.031} / 0.005 \\
 & $t_3$ & 0.147 / 0.084 & 0.091 / 0.042 & \textit{0.035} / 0.007 \\
 & $t_5$ & 0.150 / 0.087 & 0.091 / 0.040 & \textit{0.035} / 0.005 \\
 & $t_{20}$ & 0.159 / 0.093 & 0.100 / 0.044 & \textit{0.041} / 0.007 \\
\addlinespace[2pt]
5000 & $N(0,1)$ & 0.101 / 0.098 & 0.053 / 0.048 & 0.014 / 0.009 \\
 & $t_1$ & 0.101 / 0.096 & 0.051 / 0.047 & 0.011 / 0.008 \\
 & $t_3$ & 0.102 / 0.097 & 0.053 / 0.046 & 0.011 / 0.009 \\
 & $t_5$ & 0.103 / 0.096 & 0.052 / 0.045 & 0.013 / 0.007 \\
 & $t_{20}$ & 0.104 / 0.098 & 0.053 / 0.047 & 0.013 / 0.010 \\
\addlinespace[2pt]
10000 & $N(0,1)$ & 0.094 / 0.091 & 0.050 / 0.043 & 0.009 / 0.007 \\
 & $t_1$ & 0.099 / 0.097 & 0.049 / 0.047 & 0.008 / 0.007 \\
 & $t_3$ & 0.097 / 0.095 & 0.049 / 0.045 & 0.013 / 0.010 \\
 & $t_5$ & 0.100 / 0.098 & 0.052 / 0.049 & 0.011 / 0.010 \\
 & $t_{20}$ & 0.102 / 0.096 & 0.053 / 0.050 & 0.012 / 0.011 \\
\bottomrule
\end{tabular}
\begin{flushleft}\footnotesize Notes: Monte Carlo rejection frequencies. The first number in each cell corresponds to $T_n$ and the second to $T_{n,\mathrm{Lin}}$.\end{flushleft}
\end{table}

\begin{table}[!htbp]
\centering
\small
\setlength{\tabcolsep}{7pt}
\caption{Empirical size under the MA(1) null design. Entries are $T_n/T_{n,\mathrm{Lin}}$.}
\label{tab:size_ma1}
\begin{tabular}{ccccc}
\toprule
$T$ & Innovation & $\alpha=0.10$ & $\alpha=0.05$ & $\alpha=0.01$ \\
\midrule
250 & $N(0,1)$ & \textit{0.266} / 0.083 & \textit{0.188} / 0.034 & \textit{0.098} / 0.002 \\
 & $t_1$ & \textit{0.204} / 0.084 & \textit{0.136} / 0.036 & \textit{0.062} / 0.003 \\
 & $t_3$ & \textit{0.238} / 0.084 & \textit{0.162} / 0.034 & \textit{0.080} / 0.003 \\
 & $t_5$ & \textit{0.247} / 0.081 & \textit{0.168} / 0.033 & \textit{0.084} / 0.003 \\
 & $t_{20}$ & \textit{0.260} / 0.080 & \textit{0.179} / 0.033 & \textit{0.093} / 0.003 \\
\addlinespace[2pt]
500 & $N(0,1)$ & 0.168 / 0.089 & \textit{0.103} / 0.039 & \textit{0.045} / 0.004 \\
 & $t_1$ & 0.145 / 0.089 & 0.082 / 0.037 & \textit{0.029} / 0.004 \\
 & $t_3$ & 0.168 / 0.089 & 0.099 / 0.039 & \textit{0.038} / 0.005 \\
 & $t_5$ & 0.160 / 0.085 & 0.096 / 0.037 & \textit{0.038} / 0.005 \\
 & $t_{20}$ & 0.173 / 0.090 & \textit{0.109} / 0.042 & \textit{0.042} / 0.004 \\
\addlinespace[2pt]
1000 & $N(0,1)$ & 0.133 / 0.097 & 0.071 / 0.045 & \textit{0.022} / 0.008 \\
 & $t_1$ & 0.115 / 0.090 & 0.061 / 0.042 & 0.016 / 0.007 \\
 & $t_3$ & 0.126 / 0.095 & 0.064 / 0.044 & \textit{0.021} / 0.006 \\
 & $t_5$ & 0.122 / 0.089 & 0.064 / 0.040 & 0.018 / 0.006 \\
 & $t_{20}$ & 0.128 / 0.089 & 0.071 / 0.042 & \textit{0.021} / 0.006 \\
\addlinespace[2pt]
5000 & $N(0,1)$ & 0.094 / 0.093 & 0.049 / 0.043 & 0.010 / 0.007 \\
 & $t_1$ & 0.099 / 0.096 & 0.048 / 0.045 & 0.008 / 0.007 \\
 & $t_3$ & 0.095 / 0.093 & 0.046 / 0.045 & 0.007 / 0.006 \\
 & $t_5$ & 0.100 / 0.097 & 0.051 / 0.049 & 0.012 / 0.010 \\
 & $t_{20}$ & 0.097 / 0.095 & 0.051 / 0.046 & 0.010 / 0.008 \\
\addlinespace[2pt]
10000 & $N(0,1)$ & 0.099 / 0.096 & 0.045 / 0.046 & 0.010 / 0.010 \\
 & $t_1$ & 0.104 / 0.103 & 0.053 / 0.052 & 0.011 / 0.011 \\
 & $t_3$ & 0.095 / 0.093 & 0.048 / 0.046 & 0.009 / 0.009 \\
 & $t_5$ & 0.100 / 0.097 & 0.049 / 0.047 & 0.007 / 0.007 \\
 & $t_{20}$ & 0.100 / 0.097 & 0.049 / 0.048 & 0.010 / 0.009 \\
\bottomrule
\end{tabular}
\begin{flushleft}\footnotesize Notes: Monte Carlo rejection frequencies. The first number in each cell corresponds to $T_n$ and the second to $T_{n,\mathrm{Lin}}$.\end{flushleft}
\end{table}

\begin{table}[!htbp]
\centering
\small
\setlength{\tabcolsep}{7pt}
\caption{Empirical size under the TAR null design. Entries are $T_n/T_{n,\mathrm{Lin}}$.}
\label{tab:size_tar}
\begin{tabular}{ccccc}
\toprule
$T$ & Innovation & $\alpha=0.10$ & $\alpha=0.05$ & $\alpha=0.01$ \\
\midrule
250 & $N(0,1)$ & \textit{0.435} / 0.077 & \textit{0.351} / 0.029 & \textit{0.235} / 0.002 \\
 & $t_1$ & 0.116 / 0.074 & 0.075 / 0.028 & \textit{0.026} / 0.001 \\
 & $t_3$ & \textit{0.262} / 0.073 & \textit{0.200} / 0.029 & \textit{0.118} / 0.001 \\
 & $t_5$ & \textit{0.334} / 0.078 & \textit{0.268} / 0.030 & \textit{0.172} / 0.003 \\
 & $t_{20}$ & \textit{0.430} / 0.074 & \textit{0.347} / 0.028 & \textit{0.228} / 0.001 \\
\addlinespace[2pt]
500 & $N(0,1)$ & \textit{0.295} / 0.089 & \textit{0.227} / 0.039 & \textit{0.137} / 0.004 \\
 & $t_1$ & 0.099 / 0.080 & 0.057 / 0.033 & 0.018 / 0.004 \\
 & $t_3$ & 0.168 / 0.080 & \textit{0.119} / 0.036 & \textit{0.059} / 0.004 \\
 & $t_5$ & \textit{0.206} / 0.084 & \textit{0.153} / 0.038 & \textit{0.086} / 0.004 \\
 & $t_{20}$ & \textit{0.278} / 0.083 & \textit{0.212} / 0.035 & \textit{0.124} / 0.005 \\
\addlinespace[2pt]
1000 & $N(0,1)$ & 0.194 / 0.093 & \textit{0.136} / 0.045 & \textit{0.070} / 0.005 \\
 & $t_1$ & 0.100 / 0.089 & 0.052 / 0.041 & 0.014 / 0.006 \\
 & $t_3$ & 0.129 / 0.086 & 0.079 / 0.040 & \textit{0.031} / 0.006 \\
 & $t_5$ & 0.136 / 0.086 & 0.089 / 0.039 & \textit{0.043} / 0.005 \\
 & $t_{20}$ & 0.180 / 0.086 & \textit{0.121} / 0.041 & \textit{0.062} / 0.005 \\
\addlinespace[2pt]
5000 & $N(0,1)$ & 0.110 / 0.099 & 0.061 / 0.046 & \textit{0.021} / 0.008 \\
 & $t_1$ & 0.095 / 0.095 & 0.046 / 0.045 & 0.011 / 0.008 \\
 & $t_3$ & 0.106 / 0.100 & 0.056 / 0.051 & 0.016 / 0.009 \\
 & $t_5$ & 0.108 / 0.095 & 0.059 / 0.046 & 0.016 / 0.008 \\
 & $t_{20}$ & 0.106 / 0.096 & 0.059 / 0.045 & 0.017 / 0.009 \\
\addlinespace[2pt]
10000 & $N(0,1)$ & 0.101 / 0.094 & 0.053 / 0.048 & 0.015 / 0.008 \\
 & $t_1$ & 0.101 / 0.097 & 0.050 / 0.048 & 0.010 / 0.009 \\
 & $t_3$ & 0.100 / 0.100 & 0.053 / 0.051 & 0.011 / 0.009 \\
 & $t_5$ & 0.107 / 0.100 & 0.056 / 0.051 & 0.013 / 0.009 \\
 & $t_{20}$ & 0.104 / 0.097 & 0.056 / 0.049 & 0.013 / 0.009 \\
\bottomrule
\end{tabular}
\begin{flushleft}\footnotesize Notes: Monte Carlo rejection frequencies. The first number in each cell corresponds to $T_n$ and the second to $T_{n,\mathrm{Lin}}$.\end{flushleft}
\end{table}

The empirical size results reveal marked differences between the original statistic $T_n$ and its linearized counterpart $T_{n,\mathrm{Lin}}$. For small and moderate sample sizes, particularly for (T=250) and (T=500), the original statistic displays substantial over-rejection, with empirical rejection frequencies exceeding the corresponding nominal significance levels. This effect is visible across several innovation distributions and data-generating processes, and is consistent with the finite-sample influence of the degenerate second-order component of the U-statistic. As the sample size increases, this distortion becomes progressively smaller and the empirical size of $T_n$ approaches the nominal levels.

By contrast, $T_{n,\mathrm{Lin}}$ exhibits substantially better size control in finite samples. In some configurations, especially for the smallest sample sizes and under heavier-tailed innovations, the linearized statistic is conservative, in the sense that its empirical rejection probability lies below the nominal level. Nevertheless, this conservativeness is generally less pronounced than the over-rejection observed for $T_n$. Moreover, the discrepancy diminishes as T increases, and for large samples the empirical rejection frequencies of both statistics are close to their nominal values. Overall, the results indicate that the linearization substantially improves finite-sample calibration, particularly when the available sample size is limited.

The power experiments are based on an AR(1) process subject to a single
change-point in its autoregressive coefficient. Specifically,
$$
X_t=
\begin{cases}
	\phi_1 X_{t-1}+\varepsilon_t, 	& t\leq \lfloor s^*T\rfloor,\\[1mm]
	\phi_2 X_{t-1}+\varepsilon_t, 	& t> \lfloor s^*T\rfloor,
\end{cases}
$$
where
$$
\phi_1=0.8, \qquad \phi_2\in\{0.4, 0.2,0,-0.2,-0.4\},  \qquad s^*=\frac{1}{2}.$$

Thus, the magnitude of the change-point increases as $\phi_2$ moves
further away from its pre-break value $\phi_1=0.8$. The experiment therefore
allows us to examine how power varies with both the sample size and the
magnitude of the break.

Empirical power is computed as the proportion of Monte Carlo replications in
which the null hypothesis of parameter stability is rejected. As in the size
experiments, rejection frequencies are obtained at the $10\%$, $5\%$, and
$1\%$ significance levels for both statistics.

Tables~\ref{tab:power_p04}--\ref{tab:power_m08} report empirical rejection frequencies under the single-break AR(1) alternative with $\phi_1=0.8$ and true break fraction $s^*=1/2$. Results are shown separately for each post-break coefficient $\phi_2$. Those empirical powers which are not interpretable due to the size problems indicated in Table~\ref{tab:size_ar1} are written in italic font. The last two columns report the Monte Carlo mean and standard deviation of the estimated break fraction, $\hat s^*=\hat k/n$, for each statistic.

\begin{table}[!htbp]
\centering
\scriptsize
\setlength{\tabcolsep}{3.8pt}
\caption{Empirical power and change-point localization for $s^*=1/2$, $\phi_1=0.8$, and $\phi_2=0.4$. Rejection-frequency entries are $T_n/T_{n,\mathrm{Lin}}$; localization entries are mean (standard deviation).}
\label{tab:power_p04}
\begin{tabular}{ccccc cc}
\toprule
$T$ & Innovation & $\alpha=0.10$ & $\alpha=0.05$ & $\alpha=0.01$ & $\hat s^*_{T_n}$ & $\hat s^*_{T_{n,\mathrm{Lin}}}$ \\
\midrule
250 & $N(0,1)$ & \textit{0.508} / 0.173 & \textit{0.420} / 0.089 & \textit{0.273} / 0.011 & 0.302 (0.241) & 0.486 (0.194) \\
 & $t_1$ & \textit{0.670} / 0.303 & \textit{0.585} / 0.171 & \textit{0.426} / 0.024 & 0.367 (0.187) & 0.462 (0.158) \\
 & $t_3$ & \textit{0.504} / 0.177 & \textit{0.416} / 0.089 & \textit{0.267} / 0.012 & 0.329 (0.235) & 0.486 (0.193) \\
 & $t_5$ & \textit{0.495} / 0.172 & \textit{0.407} / 0.087 & \textit{0.261} / 0.010 & 0.311 (0.239) & 0.488 (0.194) \\
 & $t_{20}$ & \textit{0.508} / 0.176 & \textit{0.421} / 0.090 & \textit{0.276} / 0.011 & 0.310 (0.243) & 0.489 (0.192) \\
\addlinespace[2pt]
500 & $N(0,1)$ & \textit{0.561} / 0.321 & \textit{0.464} / 0.202 & \textit{0.287} / 0.054 & 0.383 (0.225) & 0.488 (0.169) \\
 & $t_1$ & 0.807 / 0.562 & \textit{0.736} / 0.411 & \textit{0.562} / 0.146 & 0.379 (0.172) & 0.470 (0.126) \\
 & $t_3$ & \textit{0.554} / 0.331 & \textit{0.463} / 0.212 & \textit{0.292} / 0.055 & 0.388 (0.215) & 0.487 (0.167) \\
 & $t_5$ & \textit{0.553} / 0.322 & \textit{0.452} / 0.200 & \textit{0.280} / 0.052 & 0.382 (0.221) & 0.487 (0.168) \\
 & $t_{20}$ & \textit{0.551} / 0.322 & \textit{0.454} / 0.202 & \textit{0.282} / 0.053 & 0.384 (0.222) & 0.488 (0.168) \\
\addlinespace[2pt]
1000 & $N(0,1)$ & 0.702 / 0.574 & \textit{0.617} / 0.441 & \textit{0.422} / 0.197 & 0.444 (0.166) & 0.491 (0.128) \\
 & $t_1$ & 0.938 / 0.856 & 0.896 / 0.762 & \textit{0.770} / 0.486 & 0.417 (0.141) & 0.482 (0.084) \\
 & $t_3$ & 0.709 / 0.570 & 0.617 / 0.437 & \textit{0.425} / 0.195 & 0.441 (0.168) & 0.491 (0.131) \\
 & $t_5$ & 0.694 / 0.560 & 0.604 / 0.428 & \textit{0.407} / 0.183 & 0.444 (0.170) & 0.491 (0.132) \\
 & $t_{20}$ & 0.701 / 0.568 & 0.611 / 0.440 & \textit{0.419} / 0.192 & 0.447 (0.168) & 0.493 (0.132) \\
\addlinespace[2pt]
5000 & $N(0,1)$ & 0.999 / 0.998 & 0.997 / 0.995 & 0.986 / 0.970 & 0.489 (0.048) & 0.498 (0.042) \\
 & $t_1$ & 1.000 / 1.000 & 1.000 / 1.000 & 1.000 / 1.000 & 0.488 (0.030) & 0.495 (0.024) \\
 & $t_3$ & 0.998 / 0.998 & 0.997 / 0.994 & 0.987 / 0.970 & 0.489 (0.047) & 0.497 (0.042) \\
 & $t_5$ & 0.999 / 0.997 & 0.996 / 0.994 & 0.982 / 0.968 & 0.489 (0.050) & 0.498 (0.044) \\
 & $t_{20}$ & 0.999 / 0.998 & 0.996 / 0.993 & 0.985 / 0.969 & 0.490 (0.048) & 0.498 (0.043) \\
\addlinespace[2pt]
10000 & $N(0,1)$ & 1.000 / 1.000 & 1.000 / 1.000 & 1.000 / 1.000 & 0.494 (0.026) & 0.498 (0.023) \\
 & $t_1$ & 1.000 / 1.000 & 1.000 / 1.000 & 1.000 / 1.000 & 0.494 (0.015) & 0.497 (0.013) \\
 & $t_3$ & 1.000 / 1.000 & 1.000 / 1.000 & 1.000 / 1.000 & 0.494 (0.026) & 0.498 (0.023) \\
 & $t_5$ & 1.000 / 1.000 & 1.000 / 1.000 & 1.000 / 1.000 & 0.493 (0.027) & 0.498 (0.024) \\
 & $t_{20}$ & 1.000 / 1.000 & 1.000 / 1.000 & 1.000 / 1.000 & 0.494 (0.026) & 0.499 (0.024) \\
\bottomrule
\end{tabular}
\begin{flushleft}\footnotesize Notes: The true break fraction is $s^*=0.5$. The first number in each rejection-frequency cell corresponds to $T_n$ and the second to $T_{n,\mathrm{Lin}}$. The columns $\hat s^*_{T_n}$ and $\hat s^*_{T_{n,\mathrm{Lin}}}$ report the Monte Carlo mean of $\hat k/n$, with the Monte Carlo standard deviation in parentheses.\end{flushleft}
\end{table}

\begin{table}[!htbp]
\centering
\scriptsize
\setlength{\tabcolsep}{3.8pt}
\caption{Empirical power and change-point localization for $s^*=1/2$, $\phi_1=0.8$, and $\phi_2=0.2$. Rejection-frequency entries are $T_n/T_{n,\mathrm{Lin}}$; localization entries are mean (standard deviation).}
\label{tab:power_p02}
\begin{tabular}{ccccc cc}
\toprule
$T$ & Innovation & $\alpha=0.10$ & $\alpha=0.05$ & $\alpha=0.01$ & $\hat s^*_{T_n}$ & $\hat s^*_{T_{n,\mathrm{Lin}}}$ \\
\midrule
250 & $N(0,1)$ & \textit{0.681} / 0.291 & \textit{0.598} / 0.166 & \textit{0.439} / 0.025 & 0.310 (0.230) & 0.490 (0.168) \\
 & $t_1$ & \textit{0.865} / 0.576 & \textit{0.809} / 0.394 & \textit{0.664} / 0.089 & 0.373 (0.162) & 0.468 (0.115) \\
 & $t_3$ & \textit{0.703} / 0.330 & \textit{0.623} / 0.196 & \textit{0.465} / 0.032 & 0.334 (0.219) & 0.487 (0.161) \\
 & $t_5$ & \textit{0.685} / 0.306 & \textit{0.602} / 0.182 & \textit{0.448} / 0.033 & 0.317 (0.225) & 0.488 (0.164) \\
 & $t_{20}$ & \textit{0.681} / 0.299 & \textit{0.599} / 0.169 & \textit{0.441} / 0.027 & 0.310 (0.230) & 0.491 (0.170) \\
\addlinespace[2pt]
500 & $N(0,1)$ & \textit{0.797} / 0.575 & \textit{0.724} / 0.430 & \textit{0.564} / 0.166 & 0.398 (0.191) & 0.490 (0.129) \\
 & $t_1$ & 0.971 / 0.895 & \textit{0.950} / 0.801 & \textit{0.871} / 0.484 & 0.403 (0.140) & 0.477 (0.078) \\
 & $t_3$ & \textit{0.821} / 0.619 & \textit{0.755} / 0.476 & \textit{0.592} / 0.199 & 0.408 (0.177) & 0.490 (0.118) \\
 & $t_5$ & \textit{0.805} / 0.588 & \textit{0.736} / 0.445 & \textit{0.575} / 0.181 & 0.404 (0.185) & 0.492 (0.125) \\
 & $t_{20}$ & \textit{0.798} / 0.564 & \textit{0.726} / 0.425 & \textit{0.561} / 0.169 & 0.398 (0.192) & 0.491 (0.128) \\
\addlinespace[2pt]
1000 & $N(0,1)$ & 0.942 / 0.877 & \textit{0.909} / 0.793 & \textit{0.811} / 0.553 & 0.459 (0.116) & 0.494 (0.082) \\
 & $t_1$ & 1.000 / 0.997 & 0.999 / 0.993 & \textit{0.992} / 0.939 & 0.447 (0.098) & 0.488 (0.044) \\
 & $t_3$ & 0.961 / 0.912 & 0.936 / 0.843 & \textit{0.850} / 0.618 & 0.461 (0.107) & 0.494 (0.074) \\
 & $t_5$ & 0.952 / 0.894 & 0.922 / 0.818 & \textit{0.826} / 0.575 & 0.459 (0.110) & 0.492 (0.079) \\
 & $t_{20}$ & 0.945 / 0.875 & 0.913 / 0.798 & \textit{0.809} / 0.550 & 0.460 (0.113) & 0.494 (0.080) \\
\addlinespace[2pt]
5000 & $N(0,1)$ & 1.000 / 1.000 & 1.000 / 1.000 & 1.000 / 1.000 & 0.491 (0.025) & 0.498 (0.021) \\
 & $t_1$ & 1.000 / 1.000 & 1.000 / 1.000 & 1.000 / 1.000 & 0.493 (0.015) & 0.497 (0.011) \\
 & $t_3$ & 1.000 / 1.000 & 1.000 / 1.000 & 1.000 / 1.000 & 0.492 (0.023) & 0.498 (0.019) \\
 & $t_5$ & 1.000 / 1.000 & 1.000 / 1.000 & 1.000 / 1.000 & 0.493 (0.023) & 0.499 (0.020) \\
 & $t_{20}$ & 1.000 / 1.000 & 1.000 / 1.000 & 1.000 / 1.000 & 0.492 (0.026) & 0.498 (0.021) \\
\addlinespace[2pt]
10000 & $N(0,1)$ & 1.000 / 1.000 & 1.000 / 1.000 & 1.000 / 1.000 & 0.496 (0.014) & 0.499 (0.011) \\
 & $t_1$ & 1.000 / 1.000 & 1.000 / 1.000 & 1.000 / 1.000 & 0.497 (0.007) & 0.499 (0.005) \\
 & $t_3$ & 1.000 / 1.000 & 1.000 / 1.000 & 1.000 / 1.000 & 0.496 (0.011) & 0.499 (0.009) \\
 & $t_5$ & 1.000 / 1.000 & 1.000 / 1.000 & 1.000 / 1.000 & 0.496 (0.013) & 0.499 (0.010) \\
 & $t_{20}$ & 1.000 / 1.000 & 1.000 / 1.000 & 1.000 / 1.000 & 0.495 (0.013) & 0.499 (0.010) \\
\bottomrule
\end{tabular}
\begin{flushleft}\footnotesize Notes: The true break fraction is $s^*=0.5$. The first number in each rejection-frequency cell corresponds to $T_n$ and the second to $T_{n,\mathrm{Lin}}$. The columns $\hat s^*_{T_n}$ and $\hat s^*_{T_{n,\mathrm{Lin}}}$ report the Monte Carlo mean of $\hat k/n$, with the Monte Carlo standard deviation in parentheses.\end{flushleft}
\end{table}

\begin{table}[!htbp]
\centering
\scriptsize
\setlength{\tabcolsep}{3.8pt}
\caption{Empirical power and change-point localization for $s^*=1/2$, $\phi_1=0.8$, and $\phi_2=0$. Rejection-frequency entries are $T_n/T_{n,\mathrm{Lin}}$; localization entries are mean (standard deviation).}
\label{tab:power_zero}
\begin{tabular}{ccccc cc}
\toprule
$T$ & Innovation & $\alpha=0.10$ & $\alpha=0.05$ & $\alpha=0.01$ & $\hat s^*_{T_n}$ & $\hat s^*_{T_{n,\mathrm{Lin}}}$ \\
\midrule
250 & $N(0,1)$ & \textit{0.821} / 0.415 & \textit{0.761} / 0.274 & \textit{0.628} / 0.059 & 0.319 (0.219) & 0.493 (0.149) \\
 & $t_1$ & \textit{0.982} / 0.841 & \textit{0.969} / 0.696 & \textit{0.918} / 0.277 & 0.387 (0.140) & 0.471 (0.082) \\
 & $t_3$ & \textit{0.852} / 0.483 & \textit{0.801} / 0.332 & \textit{0.673} / 0.086 & 0.344 (0.201) & 0.487 (0.135) \\
 & $t_5$ & \textit{0.836} / 0.444 & \textit{0.781} / 0.298 & \textit{0.649} / 0.069 & 0.337 (0.211) & 0.489 (0.147) \\
 & $t_{20}$ & \textit{0.829} / 0.419 & \textit{0.771} / 0.275 & \textit{0.637} / 0.066 & 0.319 (0.216) & 0.491 (0.150) \\
\addlinespace[2pt]
500 & $N(0,1)$ & \textit{0.939} / 0.768 & \textit{0.909} / 0.657 & \textit{0.826} / 0.361 & 0.416 (0.160) & 0.495 (0.099) \\
 & $t_1$ & 1.000 / 0.994 & \textit{0.999} / 0.982 & \textit{0.996} / 0.889 & 0.423 (0.115) & 0.483 (0.048) \\
 & $t_3$ & \textit{0.963} / 0.840 & \textit{0.941} / 0.748 & \textit{0.879} / 0.461 & 0.426 (0.140) & 0.490 (0.086) \\
 & $t_5$ & \textit{0.947} / 0.799 & \textit{0.920} / 0.693 & \textit{0.847} / 0.400 & 0.422 (0.152) & 0.493 (0.096) \\
 & $t_{20}$ & \textit{0.940} / 0.766 & \textit{0.907} / 0.653 & \textit{0.823} / 0.367 & 0.419 (0.159) & 0.493 (0.099) \\
\addlinespace[2pt]
1000 & $N(0,1)$ & 0.995 / 0.977 & \textit{0.992} / 0.954 & \textit{0.980} / 0.852 & 0.466 (0.082) & 0.496 (0.055) \\
 & $t_1$ & 1.000 / 1.000 & 1.000 / 1.000 & \textit{1.000} / 1.000 & 0.466 (0.069) & 0.492 (0.024) \\
 & $t_3$ & 0.999 / 0.991 & 0.998 / 0.981 & \textit{0.991} / 0.926 & 0.469 (0.072) & 0.495 (0.046) \\
 & $t_5$ & 0.998 / 0.987 & 0.997 / 0.971 & \textit{0.987} / 0.892 & 0.469 (0.076) & 0.495 (0.049) \\
 & $t_{20}$ & 0.996 / 0.978 & 0.993 / 0.956 & \textit{0.979} / 0.864 & 0.467 (0.082) & 0.495 (0.055) \\
\addlinespace[2pt]
5000 & $N(0,1)$ & 1.000 / 1.000 & 1.000 / 1.000 & 1.000 / 1.000 & 0.493 (0.016) & 0.499 (0.012) \\
 & $t_1$ & 1.000 / 1.000 & 1.000 / 1.000 & 1.000 / 1.000 & 0.496 (0.008) & 0.499 (0.005) \\
 & $t_3$ & 1.000 / 1.000 & 1.000 / 1.000 & 1.000 / 1.000 & 0.494 (0.013) & 0.499 (0.009) \\
 & $t_5$ & 1.000 / 1.000 & 1.000 / 1.000 & 1.000 / 1.000 & 0.494 (0.015) & 0.499 (0.011) \\
 & $t_{20}$ & 1.000 / 1.000 & 1.000 / 1.000 & 1.000 / 1.000 & 0.494 (0.015) & 0.499 (0.011) \\
\addlinespace[2pt]
10000 & $N(0,1)$ & 1.000 / 1.000 & 1.000 / 1.000 & 1.000 / 1.000 & 0.497 (0.008) & 0.499 (0.006) \\
 & $t_1$ & 1.000 / 1.000 & 1.000 / 1.000 & 1.000 / 1.000 & 0.498 (0.004) & 0.499 (0.002) \\
 & $t_3$ & 1.000 / 1.000 & 1.000 / 1.000 & 1.000 / 1.000 & 0.497 (0.007) & 0.499 (0.005) \\
 & $t_5$ & 1.000 / 1.000 & 1.000 / 1.000 & 1.000 / 1.000 & 0.497 (0.008) & 0.499 (0.005) \\
 & $t_{20}$ & 1.000 / 1.000 & 1.000 / 1.000 & 1.000 / 1.000 & 0.497 (0.008) & 0.499 (0.006) \\
\bottomrule
\end{tabular}
\begin{flushleft}\footnotesize Notes: The true break fraction is $s^*=0.5$. The first number in each rejection-frequency cell corresponds to $T_n$ and the second to $T_{n,\mathrm{Lin}}$. The columns $\hat s^*_{T_n}$ and $\hat s^*_{T_{n,\mathrm{Lin}}}$ report the Monte Carlo mean of $\hat k/n$, with the Monte Carlo standard deviation in parentheses.\end{flushleft}
\end{table}

\begin{table}[!htbp]
\centering
\scriptsize
\setlength{\tabcolsep}{3.8pt}
\caption{Empirical power and change-point localization for $s^*=1/2$, $\phi_1=0.8$, and $\phi_2=-0.2$. Rejection-frequency entries are $T_n/T_{n,\mathrm{Lin}}$; localization entries are mean (standard deviation).}
\label{tab:power_m02}
\begin{tabular}{ccccc cc}
\toprule
$T$ & Innovation & $\alpha=0.10$ & $\alpha=0.05$ & $\alpha=0.01$ & $\hat s^*_{T_n}$ & $\hat s^*_{T_{n,\mathrm{Lin}}}$ \\
\midrule
250 & $N(0,1)$ & \textit{0.914} / 0.494 & \textit{0.879} / 0.355 & \textit{0.792} / 0.108 & 0.332 (0.205) & 0.491 (0.139) \\
 & $t_1$ & \textit{0.996} / 0.895 & \textit{0.994} / 0.794 & \textit{0.982} / 0.432 & 0.393 (0.133) & 0.471 (0.074) \\
 & $t_3$ & \textit{0.935} / 0.580 & \textit{0.910} / 0.439 & \textit{0.841} / 0.148 & 0.355 (0.186) & 0.485 (0.126) \\
 & $t_5$ & \textit{0.920} / 0.531 & \textit{0.891} / 0.393 & \textit{0.812} / 0.131 & 0.343 (0.198) & 0.489 (0.137) \\
 & $t_{20}$ & \textit{0.917} / 0.495 & \textit{0.884} / 0.357 & \textit{0.798} / 0.112 & 0.331 (0.206) & 0.491 (0.142) \\
\addlinespace[2pt]
500 & $N(0,1)$ & \textit{0.985} / 0.829 & \textit{0.976} / 0.751 & \textit{0.950} / 0.525 & 0.425 (0.139) & 0.493 (0.089) \\
 & $t_1$ & 1.000 / 0.997 & \textit{1.000} / 0.991 & \textit{1.000} / 0.949 & 0.434 (0.104) & 0.484 (0.042) \\
 & $t_3$ & \textit{0.994} / 0.891 & \textit{0.990} / 0.832 & \textit{0.977} / 0.639 & 0.435 (0.119) & 0.490 (0.076) \\
 & $t_5$ & \textit{0.990} / 0.862 & \textit{0.984} / 0.791 & \textit{0.965} / 0.571 & 0.431 (0.127) & 0.492 (0.083) \\
 & $t_{20}$ & \textit{0.983} / 0.831 & \textit{0.975} / 0.756 & \textit{0.953} / 0.537 & 0.425 (0.140) & 0.495 (0.090) \\
\addlinespace[2pt]
1000 & $N(0,1)$ & 1.000 / 0.985 & \textit{1.000} / 0.975 & \textit{0.999} / 0.937 & 0.471 (0.061) & 0.496 (0.045) \\
 & $t_1$ & 1.000 / 1.000 & 1.000 / 1.000 & \textit{1.000} / 1.000 & 0.473 (0.057) & 0.493 (0.021) \\
 & $t_3$ & 1.000 / 0.995 & 1.000 / 0.991 & \textit{1.000} / 0.973 & 0.473 (0.056) & 0.495 (0.036) \\
 & $t_5$ & 1.000 / 0.989 & 1.000 / 0.981 & \textit{0.999} / 0.952 & 0.473 (0.058) & 0.496 (0.042) \\
 & $t_{20}$ & 1.000 / 0.985 & 0.999 / 0.976 & \textit{0.999} / 0.938 & 0.473 (0.059) & 0.497 (0.043) \\
\addlinespace[2pt]
5000 & $N(0,1)$ & 1.000 / 1.000 & 1.000 / 1.000 & 1.000 / 1.000 & 0.495 (0.012) & 0.499 (0.007) \\
 & $t_1$ & 1.000 / 1.000 & 1.000 / 1.000 & 1.000 / 1.000 & 0.497 (0.006) & 0.499 (0.003) \\
 & $t_3$ & 1.000 / 1.000 & 1.000 / 1.000 & 1.000 / 1.000 & 0.495 (0.010) & 0.499 (0.006) \\
 & $t_5$ & 1.000 / 1.000 & 1.000 / 1.000 & 1.000 / 1.000 & 0.495 (0.011) & 0.499 (0.007) \\
 & $t_{20}$ & 1.000 / 1.000 & 1.000 / 1.000 & 1.000 / 1.000 & 0.495 (0.011) & 0.499 (0.007) \\
\addlinespace[2pt]
10000 & $N(0,1)$ & 1.000 / 1.000 & 1.000 / 1.000 & 1.000 / 1.000 & 0.497 (0.006) & 0.499 (0.003) \\
 & $t_1$ & 1.000 / 1.000 & 1.000 / 1.000 & 1.000 / 1.000 & 0.498 (0.003) & 0.500 (0.002) \\
 & $t_3$ & 1.000 / 1.000 & 1.000 / 1.000 & 1.000 / 1.000 & 0.498 (0.005) & 0.500 (0.003) \\
 & $t_5$ & 1.000 / 1.000 & 1.000 / 1.000 & 1.000 / 1.000 & 0.497 (0.005) & 0.500 (0.003) \\
 & $t_{20}$ & 1.000 / 1.000 & 1.000 / 1.000 & 1.000 / 1.000 & 0.497 (0.006) & 0.500 (0.003) \\
\bottomrule
\end{tabular}
\begin{flushleft}\footnotesize Notes: The true break fraction is $s^*=0.5$. The first number in each rejection-frequency cell corresponds to $T_n$ and the second to $T_{n,\mathrm{Lin}}$. The columns $\hat s^*_{T_n}$ and $\hat s^*_{T_{n,\mathrm{Lin}}}$ report the Monte Carlo mean of $\hat k/n$, with the Monte Carlo standard deviation in parentheses.\end{flushleft}
\end{table}

\begin{table}[!htbp]
\centering
\scriptsize
\setlength{\tabcolsep}{3.8pt}
\caption{Empirical power and change-point localization for $s^*=1/2$, $\phi_1=0.8$, and $\phi_2=-0.4$. Rejection-frequency entries are $T_n/T_{n,\mathrm{Lin}}$; localization entries are mean (standard deviation).}
\label{tab:power_m04}
\begin{tabular}{ccccc cc}
\toprule
$T$ & Innovation & $\alpha=0.10$ & $\alpha=0.05$ & $\alpha=0.01$ & $\hat s^*_{T_n}$ & $\hat s^*_{T_{n,\mathrm{Lin}}}$ \\
\midrule
250 & $N(0,1)$ & \textit{0.947} / 0.488 & \textit{0.923} / 0.372 & \textit{0.873} / 0.142 & 0.334 (0.196) & 0.492 (0.148) \\
 & $t_1$ & \textit{0.998} / 0.827 & \textit{0.997} / 0.730 & \textit{0.992} / 0.399 & 0.396 (0.128) & 0.466 (0.090) \\
 & $t_3$ & \textit{0.965} / 0.546 & \textit{0.952} / 0.429 & \textit{0.915} / 0.187 & 0.361 (0.176) & 0.477 (0.137) \\
 & $t_5$ & \textit{0.954} / 0.510 & \textit{0.936} / 0.395 & \textit{0.891} / 0.160 & 0.344 (0.188) & 0.484 (0.142) \\
 & $t_{20}$ & \textit{0.950} / 0.491 & \textit{0.931} / 0.375 & \textit{0.882} / 0.146 & 0.335 (0.195) & 0.490 (0.144) \\
\addlinespace[2pt]
500 & $N(0,1)$ & \textit{0.992} / 0.746 & \textit{0.988} / 0.678 & \textit{0.978} / 0.513 & 0.428 (0.129) & 0.493 (0.110) \\
 & $t_1$ & 1.000 / 0.975 & \textit{1.000} / 0.961 & \textit{1.000} / 0.886 & 0.439 (0.098) & 0.482 (0.052) \\
 & $t_3$ & \textit{0.997} / 0.789 & \textit{0.996} / 0.732 & \textit{0.990} / 0.583 & 0.437 (0.111) & 0.487 (0.100) \\
 & $t_5$ & \textit{0.996} / 0.771 & \textit{0.994} / 0.707 & \textit{0.988} / 0.543 & 0.435 (0.117) & 0.490 (0.103) \\
 & $t_{20}$ & \textit{0.993} / 0.747 & \textit{0.989} / 0.683 & \textit{0.981} / 0.519 & 0.431 (0.125) & 0.494 (0.110) \\
\addlinespace[2pt]
1000 & $N(0,1)$ & 1.000 / 0.930 & \textit{1.000} / 0.910 & \textit{1.000} / 0.855 & 0.475 (0.052) & 0.497 (0.063) \\
 & $t_1$ & 1.000 / 0.999 & 1.000 / 0.999 & \textit{1.000} / 0.996 & 0.476 (0.051) & 0.492 (0.024) \\
 & $t_3$ & 1.000 / 0.947 & 1.000 / 0.934 & \textit{1.000} / 0.893 & 0.475 (0.048) & 0.494 (0.056) \\
 & $t_5$ & 1.000 / 0.932 & 1.000 / 0.914 & \textit{1.000} / 0.863 & 0.475 (0.051) & 0.496 (0.062) \\
 & $t_{20}$ & 1.000 / 0.928 & 1.000 / 0.909 & \textit{1.000} / 0.853 & 0.474 (0.052) & 0.496 (0.064) \\
\addlinespace[2pt]
5000 & $N(0,1)$ & 1.000 / 1.000 & 1.000 / 1.000 & 1.000 / 1.000 & 0.495 (0.010) & 0.499 (0.006) \\
 & $t_1$ & 1.000 / 1.000 & 1.000 / 1.000 & 1.000 / 1.000 & 0.497 (0.005) & 0.499 (0.003) \\
 & $t_3$ & 1.000 / 1.000 & 1.000 / 1.000 & 1.000 / 1.000 & 0.496 (0.009) & 0.499 (0.005) \\
 & $t_5$ & 1.000 / 1.000 & 1.000 / 1.000 & 1.000 / 1.000 & 0.495 (0.009) & 0.499 (0.005) \\
 & $t_{20}$ & 1.000 / 1.000 & 1.000 / 1.000 & 1.000 / 1.000 & 0.495 (0.009) & 0.499 (0.006) \\
\addlinespace[2pt]
10000 & $N(0,1)$ & 1.000 / 1.000 & 1.000 / 1.000 & 1.000 / 1.000 & 0.497 (0.005) & 0.500 (0.002) \\
 & $t_1$ & 1.000 / 1.000 & 1.000 / 1.000 & 1.000 / 1.000 & 0.499 (0.003) & 0.500 (0.001) \\
 & $t_3$ & 1.000 / 1.000 & 1.000 / 1.000 & 1.000 / 1.000 & 0.498 (0.004) & 0.500 (0.002) \\
 & $t_5$ & 1.000 / 1.000 & 1.000 / 1.000 & 1.000 / 1.000 & 0.498 (0.005) & 0.500 (0.002) \\
 & $t_{20}$ & 1.000 / 1.000 & 1.000 / 1.000 & 1.000 / 1.000 & 0.498 (0.005) & 0.500 (0.002) \\
\bottomrule
\end{tabular}
\begin{flushleft}\footnotesize Notes: The true break fraction is $s^*=0.5$. The first number in each rejection-frequency cell corresponds to $T_n$ and the second to $T_{n,\mathrm{Lin}}$. The columns $\hat s^*_{T_n}$ and $\hat s^*_{T_{n,\mathrm{Lin}}}$ report the Monte Carlo mean of $\hat k/n$, with the Monte Carlo standard deviation in parentheses.\end{flushleft}
\end{table}

\begin{table}[!htbp]
\centering
\scriptsize
\setlength{\tabcolsep}{3.8pt}
\caption{Empirical power and change-point localization for $s^*=1/2$, $\phi_1=0.8$, and $\phi_2=-0.6$. Rejection-frequency entries are $T_n/T_{n,\mathrm{Lin}}$; localization entries are mean (standard deviation).}
\label{tab:power_m06}
\begin{tabular}{ccccc cc}
\toprule
$T$ & Innovation & $\alpha=0.10$ & $\alpha=0.05$ & $\alpha=0.01$ & $\hat s^*_{T_n}$ & $\hat s^*_{T_{n,\mathrm{Lin}}}$ \\
\midrule
250 & $N(0,1)$ & \textit{0.930} / 0.483 & \textit{0.910} / 0.379 & \textit{0.867} / 0.171 & 0.334 (0.192) & 0.480 (0.149) \\
 & $t_1$ & \textit{0.992} / 0.589 & \textit{0.990} / 0.473 & \textit{0.983} / 0.207 & 0.393 (0.129) & 0.464 (0.132) \\
 & $t_3$ & \textit{0.946} / 0.478 & \textit{0.929} / 0.378 & \textit{0.899} / 0.170 & 0.357 (0.174) & 0.472 (0.149) \\
 & $t_5$ & \textit{0.936} / 0.484 & \textit{0.918} / 0.382 & \textit{0.879} / 0.171 & 0.345 (0.185) & 0.478 (0.148) \\
 & $t_{20}$ & \textit{0.933} / 0.476 & \textit{0.914} / 0.374 & \textit{0.872} / 0.170 & 0.336 (0.190) & 0.483 (0.151) \\
\addlinespace[2pt]
500 & $N(0,1)$ & \textit{0.982} / 0.628 & \textit{0.977} / 0.557 & \textit{0.965} / 0.412 & 0.428 (0.126) & 0.488 (0.130) \\
 & $t_1$ & 1.000 / 0.754 & \textit{1.000} / 0.685 & \textit{0.999} / 0.518 & 0.436 (0.100) & 0.473 (0.112) \\
 & $t_3$ & \textit{0.990} / 0.637 & \textit{0.987} / 0.567 & \textit{0.980} / 0.413 & 0.436 (0.112) & 0.478 (0.129) \\
 & $t_5$ & \textit{0.987} / 0.633 & \textit{0.983} / 0.558 & \textit{0.974} / 0.412 & 0.433 (0.116) & 0.484 (0.129) \\
 & $t_{20}$ & \textit{0.982} / \textit{0.643} & 0.978 / 0.572 & \textit{0.964} / 0.422 & 0.430 (0.122) & 0.487 (0.129) \\
\addlinespace[2pt]
1000 & $N(0,1)$ & 0.999 / 0.751 & \textit{0.999} / 0.706 & \textit{0.999} / 0.614 & 0.474 (0.050) & 0.491 (0.107) \\
 & $t_1$ & 1.000 / 0.888 & 1.000 / 0.859 & \textit{1.000} / 0.786 & 0.475 (0.052) & 0.488 (0.079) \\
 & $t_3$ & 1.000 / 0.734 & 1.000 / 0.683 & \textit{0.999} / 0.579 & 0.476 (0.047) & 0.485 (0.114) \\
 & $t_5$ & 1.000 / 0.739 & 1.000 / 0.693 & \textit{0.998} / 0.599 & 0.475 (0.048) & 0.488 (0.112) \\
 & $t_{20}$ & 0.999 / 0.749 & 0.998 / 0.703 & \textit{0.997} / 0.606 & 0.474 (0.051) & 0.490 (0.108) \\
\addlinespace[2pt]
5000 & $N(0,1)$ & 1.000 / 0.902 & 1.000 / 0.884 & 1.000 / 0.849 & 0.495 (0.009) & 0.496 (0.068) \\
 & $t_1$ & 1.000 / 1.000 & 1.000 / 1.000 & 1.000 / 0.999 & 0.497 (0.005) & 0.499 (0.011) \\
 & $t_3$ & 1.000 / 0.868 & 1.000 / 0.843 & 1.000 / 0.796 & 0.496 (0.008) & 0.496 (0.082) \\
 & $t_5$ & 1.000 / 0.890 & 1.000 / 0.870 & 1.000 / 0.828 & 0.495 (0.009) & 0.494 (0.075) \\
 & $t_{20}$ & 1.000 / 0.907 & 1.000 / 0.888 & 1.000 / 0.853 & 0.495 (0.009) & 0.496 (0.068) \\
\addlinespace[2pt]
10000 & $N(0,1)$ & 1.000 / 0.935 & 1.000 / 0.926 & 1.000 / 0.905 & 0.498 (0.004) & 0.497 (0.057) \\
 & $t_1$ & 1.000 / 1.000 & 1.000 / 1.000 & 1.000 / 1.000 & 0.499 (0.003) & 0.500 (0.004) \\
 & $t_3$ & 1.000 / 0.911 & 1.000 / 0.893 & 1.000 / 0.858 & 0.498 (0.004) & 0.499 (0.066) \\
 & $t_5$ & 1.000 / 0.918 & 1.000 / 0.903 & 1.000 / 0.877 & 0.498 (0.004) & 0.497 (0.064) \\
 & $t_{20}$ & 1.000 / 0.944 & 1.000 / 0.933 & 1.000 / 0.911 & 0.498 (0.004) & 0.497 (0.054) \\
\bottomrule
\end{tabular}
\begin{flushleft}\footnotesize Notes: The true break fraction is $s^*=0.5$. The first number in each rejection-frequency cell corresponds to $T_n$ and the second to $T_{n,\mathrm{Lin}}$. The columns $\hat s^*_{T_n}$ and $\hat s^*_{T_{n,\mathrm{Lin}}}$ report the Monte Carlo mean of $\hat k/n$, with the Monte Carlo standard deviation in parentheses.\end{flushleft}
\end{table}

\begin{table}[!htbp]
\centering
\scriptsize
\setlength{\tabcolsep}{3.8pt}
\caption{Empirical power and change-point localization for $s^*=1/2$, $\phi_1=0.8$, and $\phi_2=-0.8$. Rejection-frequency entries are $T_n/T_{n,\mathrm{Lin}}$; localization entries are mean (standard deviation).}
\label{tab:power_m08}
\begin{tabular}{ccccc cc}
\toprule
$T$ & Innovation & $\alpha=0.10$ & $\alpha=0.05$ & $\alpha=0.01$ & $\hat s^*_{T_n}$ & $\hat s^*_{T_{n,\mathrm{Lin}}}$ \\
\midrule
250 & $N(0,1)$ & \textit{0.820} / 0.705 & \textit{0.790} / 0.626 & \textit{0.733} / 0.405 & 0.348 (0.199) & 0.482 (0.113) \\
 & $t_1$ & \textit{0.941} / 0.476 & \textit{0.930} / 0.363 & \textit{0.903} / 0.152 & 0.391 (0.141) & 0.482 (0.158) \\
 & $t_3$ & \textit{0.852} / 0.656 & \textit{0.827} / 0.571 & \textit{0.776} / 0.355 & 0.365 (0.184) & 0.477 (0.122) \\
 & $t_5$ & \textit{0.834} / 0.689 & \textit{0.806} / 0.608 & \textit{0.753} / 0.395 & 0.358 (0.191) & 0.479 (0.116) \\
 & $t_{20}$ & \textit{0.820} / 0.694 & \textit{0.792} / 0.615 & \textit{0.734} / 0.400 & 0.346 (0.198) & 0.480 (0.114) \\
\addlinespace[2pt]
500 & $N(0,1)$ & \textit{0.902} / 0.871 & \textit{0.882} / 0.842 & \textit{0.843} / 0.765 & 0.435 (0.139) & 0.489 (0.078) \\
 & $t_1$ & 0.988 / 0.541 & \textit{0.984} / 0.454 & \textit{0.974} / 0.291 & 0.429 (0.108) & 0.494 (0.153) \\
 & $t_3$ & \textit{0.934} / 0.835 & \textit{0.921} / 0.798 & \textit{0.887} / 0.706 & 0.438 (0.123) & 0.487 (0.091) \\
 & $t_5$ & \textit{0.918} / 0.865 & \textit{0.899} / 0.832 & \textit{0.860} / 0.758 & 0.436 (0.132) & 0.487 (0.081) \\
 & $t_{20}$ & \textit{0.908} / 0.876 & \textit{0.892} / 0.846 & \textit{0.851} / 0.768 & 0.433 (0.137) & 0.489 (0.077) \\
\addlinespace[2pt]
1000 & $N(0,1)$ & 0.977 / 0.968 & \textit{0.970} / 0.959 & \textit{0.952} / 0.941 & 0.470 (0.066) & 0.496 (0.041) \\
 & $t_1$ & 1.000 / 0.630 & 0.999 / 0.560 & \textit{0.999} / 0.430 & 0.471 (0.057) & 0.511 (0.137) \\
 & $t_3$ & 0.989 / 0.946 & 0.986 / 0.933 & \textit{0.975} / 0.903 & 0.473 (0.058) & 0.496 (0.053) \\
 & $t_5$ & 0.984 / 0.964 & 0.978 / 0.956 & \textit{0.961} / 0.933 & 0.472 (0.061) & 0.496 (0.045) \\
 & $t_{20}$ & 0.979 / 0.967 & 0.970 / 0.959 & \textit{0.952} / 0.942 & 0.472 (0.066) & 0.496 (0.042) \\
\addlinespace[2pt]
5000 & $N(0,1)$ & 1.000 / 1.000 & 1.000 / 1.000 & 1.000 / 1.000 & 0.495 (0.010) & 0.500 (0.002) \\
 & $t_1$ & 1.000 / 0.905 & 1.000 / 0.885 & 1.000 / 0.838 & 0.496 (0.006) & 0.519 (0.072) \\
 & $t_3$ & 1.000 / 1.000 & 1.000 / 1.000 & 1.000 / 1.000 & 0.495 (0.009) & 0.500 (0.003) \\
 & $t_5$ & 1.000 / 1.000 & 1.000 / 1.000 & 1.000 / 1.000 & 0.495 (0.009) & 0.500 (0.002) \\
 & $t_{20}$ & 1.000 / 1.000 & 1.000 / 1.000 & 1.000 / 1.000 & 0.495 (0.009) & 0.500 (0.002) \\
\addlinespace[2pt]
10000 & $N(0,1)$ & 1.000 / 1.000 & 1.000 / 1.000 & 1.000 / 1.000 & 0.497 (0.005) & 0.500 (0.001) \\
 & $t_1$ & 1.000 / 0.983 & 1.000 / 0.978 & 1.000 / 0.966 & 0.498 (0.003) & 0.511 (0.036) \\
 & $t_3$ & 1.000 / 1.000 & 1.000 / 1.000 & 1.000 / 1.000 & 0.498 (0.004) & 0.500 (0.001) \\
 & $t_5$ & 1.000 / 1.000 & 1.000 / 1.000 & 1.000 / 1.000 & 0.497 (0.005) & 0.500 (0.001) \\
 & $t_{20}$ & 1.000 / 1.000 & 1.000 / 1.000 & 1.000 / 1.000 & 0.497 (0.005) & 0.500 (0.001) \\
\bottomrule
\end{tabular}
\begin{flushleft}\footnotesize Notes: The true break fraction is $s^*=0.5$. The first number in each rejection-frequency cell corresponds to $T_n$ and the second to $T_{n,\mathrm{Lin}}$. The columns $\hat s^*_{T_n}$ and $\hat s^*_{T_{n,\mathrm{Lin}}}$ report the Monte Carlo mean of $\hat k/n$, with the Monte Carlo standard deviation in parentheses.\end{flushleft}
\end{table}

The power results show that the rejection frequencies of both procedures increase with the sample size and, in general, with the magnitude of the change-point induced by the difference between $\phi_1=0.8$ and $\phi_2$. The original statistic $T_n$ often exhibits higher raw rejection frequencies than $T_{n,\mathrm{Lin}}$, especially for smaller sample sizes. However, this apparent advantage must be interpreted together with the size results, since $T_n$ also tends to over-reject under the null in finite samples. Consequently, part of the higher empirical power of $T_n$ reflects its size distortion rather than a genuine increase in discriminatory ability. The comparison therefore favors $T_{n,\mathrm{Lin}}$ in terms of overall finite-sample reliability, since it achieves substantially better size control while retaining competitive power.

Regarding change-point localization, the linearized statistic also performs better in finite samples. The estimates $\hat s^*_{T_{n,\mathrm{Lin}}}$ obtained from $T_{n,\mathrm{Lin}}$ are generally closer to the true break fraction $s^*=0.5$ than those based on $T_n$, and this improvement is particularly pronounced for T=250 and T=500. In addition, the dispersion of the estimated break location is typically smaller for the linearized procedure in these smaller samples, indicating greater precision. As the sample size increases, the difference between the two estimators becomes progressively smaller and both procedures concentrate more tightly around the true change-point. Hence, the linearized version is especially attractive in applications where accurate localization of a change-point is as important as its detection.

\section{Conclusion and Outlook}

In this paper, we have developed the asymptotic theory of the SCI under the general framework of near-epoch dependence in probability. Specifically, we have established a strong law of large numbers and a functional limit theorem for its U-statistic estimator, together with a consistent estimator of the corresponding long-run variance. This framework allows us to accommodate heavy-tailed time series without imposing moment conditions on the underlying observations, while the additional regularity assumptions arise naturally in the context of OPs. The general results for bounded U-statistics, as well as the mathematical arguments and technical lemmas developed in Appendices~\ref{appendix proof FCLT} and~\ref{appendix consistency result}, may also be useful in other statistical applications involving weakly dependent processes.

Building upon these theoretical results, we have proposed a nonparametric CUSUM-type procedure for detecting change-points in the ordinal dynamics of a single time series. Our simulation study reveals substantial size distortions of the original statistic in small and moderate samples. Its linearized counterpart considerably improves finite-sample size control while retaining competitive power across many of the scenarios considered. Moreover, it generally provides more accurate estimates of the change-point location. The results obtained under heavy-tailed innovations, including the Cauchy distribution, further illustrate the practical relevance of our theoretical framework.

The use of OPs provides several methodological advantages, including invariance under strictly increasing transformations, robustness to small perturbations that preserve the ordering of observations, and computational efficiency. In the context of change-point detection, the proposed procedures are expected to be  particularly powerful against persistent changes in serial dependence, nonlinear dynamics, or temporal complexity that induce substantial changes in the ordinal structure of the process, especially when sufficiently long samples are available on both sides of the change-point. Conversely, pure location or positive scale changes, as well as other changes that leave the OP distribution unaffected within each regime, are not expected to generate a persistent signal. 

An important distinction arises from the fact that the SCI summarizes the concentration of the OP distribution rather than characterizing the entire distribution. Different ordinal distributions may therefore yield identical SCI values. Nevertheless, the original CUSUM statistic may detect such changes through the pooling of observations from different regimes. By contrast, the linearized statistic may lose power against certain alternatives, particularly when the SCI values of the two regimes are similar.

Several directions for future research remain open. First, it would be interesting to investigate the asymptotic properties of the SCI for discretely distributed processes, using generalized OPs as introduced by \citet{schn_fis_22}. Second, the asymptotic distribution of the estimator in first-order degenerate cases, particularly under uniformly distributed OPs and serial dependence, deserves further investigation. Apart from results such as those of \cite{ban_shi_07}, relatively little is known about the OP distributions generated by many commonly used time series models. Developing an appropriate test for uniformity in serially dependent time series, along the lines of \cite{schn_sil_mar}, would provide a more rigorous basis for investigating these distributions through simulation studies than the mere examination of relative OP frequencies. Finally, a systematic characterization of the alternatives detectable by both CUSUM procedures, the asymptotic properties of their change-point location estimators, and extensions to multiple change-points constitute promising avenues for future research.

\textbf{Data Availability Statement:} No data was used for the research described in the article.

\textbf{Conflict of Interest Statement:} The authors report there are no competing interests to declare.

\textbf{Funding Statement:} Not applicable.


\bibliography{references}

@article{babbel89,
  title={Invariance principles for {U}-statistics and von {Mises} functionals},
  author={Babbel, Beate},
  journal={Journal of statistical planning and inference},
  volume={22},
  number={3},
  pages={337--354},
  year={1989},
  publisher={Elsevier}
}

@article{ban_05,
	author = {Christoph Bandt},
	journal = {Ecological Modelling},
	number = {3},
	pages = {229--238},
	title = {Ordinal time series analysis},
	volume = {182},
	year = {2005}
}

@article{ban_pom_02,
  title={Permutation entropy: a natural complexity measure for time series},
  author={Bandt, Christoph and Pompe, Bernd},
  journal={Physical Review Letters},
  volume={88},
  number={17},
  pages={174102},
  year={2002},
  publisher={APS}
}

@article{ban_shi_07,
  title={Order patterns in time series},
  author={Bandt, Christoph and Shiha, Faten},
  journal={Journal of time series analysis},
  volume={28},
  number={5},
  pages={646--665},
  year={2007},
  publisher={Wiley Online Library}
}

@misc{bet_mic_rui_26,
      title={Symmetry Testing in Time Series using Ordinal Patterns: A {U}-Statistic Approach}, 
      author={Annika Betken and Giorgio Micali and Manuel Ruiz Mar\'{i}n},
      year={2026},
      eprint={2601.14223},
      archivePrefix={arXiv},
      primaryClass={math.ST},
      url={https://arxiv.org/abs/2601.14223}, 
}

@book{billingsley,
author = {Billingsley, Patrick},
title = {Convergence of probability measures},
series = {Wiley series in probability and mathematical statistics},
publisher = {New York: Wiley},
year = {1968},
isbn = {471072427},
}

@article{borisov2015,
  title={Invariance principle for canonical {U}-and {V}-statistics based on dependent observations},
  author={Borisov, Igor Semenovich and Zhechev, Vasilii Aleksandrovich},
  journal={Siberian Advances in Mathematics},
  volume={25},
  number={1},
  pages={21--32},
  year={2015},
  publisher={Springer}
}

@article{borovkovaetal,
  title={Limit theorems for functionals of mixing processes with applications to {U}-statistics and dimension estimation},
  author={Borovkova, Svetlana and Burton, Robert and Dehling, Herold},
  journal={Transactions of the American Mathematical Society},
  volume={353},
  number={11},
  pages={4261--4318},
  year={2001}
}

@book{bradleybook,
    author = {Bradley, Richard C},
    title = {Introduction to Strong Mixing Conditions, Volume 1},
    publisher = {Kendrick Press},
    year = {2007}
}

@article{bradley05,
    author = {Bradley, Richard C},
    title = {Basic Properties of Strong Mixing Conditions. A Survey and Some Open Questions},
    journal = {Probab. Surveys},
    volume = {2},
    year = {2005},
    pages = {107--144}
}

@article{Caballero2019,
	author = {M. Victoria Caballero-Pintado and Mariano Matilla-Garc\'{i}a and Manuel Ruiz Mar\'{i}n},
	doi = {10.1080/07474938.2017.1365431},
	eprint = {https://doi.org/10.1080/07474938.2017.1365431},
	journal = {Econometric Reviews},
	number = {5},
	pages = {533--556},
	publisher = {Taylor & Francis},
	title = {Symbolic correlation integral},
	url = {https://doi.org/10.1080/07474938.2017.1365431},
	volume = {38},
	year = {2019}
 }

@book{davidson,
  title={Stochastic limit theory: An introduction for econometricians},
  author={Davidson, James},
  year={1994},
  publisher={OUP Oxford}
}

@article{dejongdavidson,
  title={Consistency of kernel estimators of heteroscedastic and autocorrelated covariance matrices},
  author={De Jong, Robert M and Davidson, James},
  journal={Econometrica},
  volume={68},
  number={2},
  pages={407--423},
  year={2000},
  publisher={JSTOR}
}

@article{deh_denk_phi_84,
  title={Invariance principles for von {M}ises and {U}-statistics},
  author={Dehling, Herold and Denker, Manfred and Philipp, Walter},
  journal={Zeitschrift f{\"u}r Wahrscheinlichkeitstheorie und verwandte Gebiete},
  volume={67},
  number={2},
  pages={139--167},
  year={1984},
  publisher={Springer}
}

@article{deh_vog_wen_wie_17, 
    title={Testing for changes in {K}endall’s tau}, 
    volume={33}, 
    DOI={10.1017/S026646661600044X}, 
    number={6}, 
    journal={Econometric Theory}, 
    publisher={Cambridge University Press}, 
    author={Dehling, Herold and Vogel, Daniel and Wendler, Martin and Wied, Dominik}, 
    year={2017}, 
    pages={1352–-1386}
}

@article{dobler2022,
  title={Functional convergence of sequential {U}-processes with size-dependent kernels},
  author={D{\"o}bler, Christian and Kasprzak, Miko{\l}aj J and Peccati, Giovanni},
  journal={The Annals of Applied Probability},
  volume={32},
  number={1},
  pages={551--601},
  year={2022},
  publisher={Institute of Mathematical Statistics}
}

@article{gra_pro_83,
  title={Measuring the strangeness of strange attractors},
  author={Grassberger, Peter and Procaccia, Itamar},
  journal={Physica D: nonlinear phenomena},
  volume={9},
  number={1-2},
  pages={189--208},
  year={1983}
}

@article{hirukawa_23,
title = {Robust Covariance Matrix Estimation in Time Series: A Review},
journal = {Econometrics and Statistics},
volume = {27},
pages = {36-61},
year = {2023},
issn = {2452-3062},
doi = {https://doi.org/10.1016/j.ecosta.2021.12.001},
url = {https://www.sciencedirect.com/science/article/pii/S2452306221001428},
author = {Masayuki Hirukawa},
}

@book{ibragimovlinnik,
    author = {Ibragimov, I. A. and Linnik, Yu. V.},
    title = {Independent and stationary sequences of random variables},
    publisher = {Wolters-Noordhoff},
    year = {1971}
}

@article{kva_95,
author = {Tarald O. Kvålseth},
title ={Coefficients of Variation for Nominal and Ordinal Categorical Data},
journal = {Perceptual and Motor Skills},
volume = {80},
number = {3},
pages = {843--847},
year = {1995},
doi = {10.2466/pms.1995.80.3.843},
URL = {https://doi.org/10.2466/pms.1995.80.3.843},
eprint = {https://doi.org/10.2466/pms.1995.80.3.843}
}

@book{lee_90,
author = {Lee, Alan J.},
address = {New York},
isbn = {0824782534},
publisher = {Dekker},
series = {Statistics 110},
title = {{U}-statistics theory and practice},
year = {1990},
}

@article{mcleish75,
  title={A maximal inequality and dependent strong laws},
  author={McLeish, Don L},
  journal={The Annals of Probability},
  volume={3},
  number={5},
  pages={829--839},
  year={1975},
  publisher={Institute of Mathematical Statistics}
}

@phdthesis{micali_26,
    author = {Giorgio Micali},
    title = {Ordinal patterns based time series analysis and applications in privacy},
    school = {University of Twente},
    year = {2026}
}

@article{schn_14, 
    title={An ordinal pattern approach to detect and to model leverage effects and dependence structures between financial time series},
    author={Schnurr, Alexander},
    journal={Statistical Papers},
    volume={55},
    pages={919--931},
    year={2014},
    publisher={Springer}
}

@article{schn_fis_22,
	author = {Alexander Schnurr and Svenja Fischer},
	journal = {Computational Statistics \& Data Analysis},
	pages = {107472},
	title = {Generalized ordinal patterns allowing for ties and their applications in hydrology},
	volume = {171},
	year = {2022}
}

@inproceedings{schn_sil_23,
  title={A Comparison of Different Representations of Ordinal Patterns and Their Usability in Data Analysis},
  author={Schnurr, Alexander and Silbernagel, Angelika},
  booktitle={2023 International Conference on Electrical, Computer and Energy Technologies (ICECET)},
  year={2023},
  organization={IEEE}
}

@article{schn_sil_mar,
author = {Alexander Schnurr and Angelika Silbernagel and Manuel Ruiz Mar\'{i}n},
title = {Limit theorems for the symbolic correlation integral and the {R}\'{e}nyi-2 entropy under short-range dependence},
journal = {Statistics},
volume = {60},
number = {1},
pages = {182--203},
year = {2026},
publisher = {Taylor \& Francis},
doi = {10.1080/02331888.2025.2552184},
}

@inproceedings{sil_schn_24b,
  title={An Overview of Various Applications of Ordinal Patterns in Data Analysis and Mathematical Statistics},
  author={Silbernagel, Angelika and Schnurr, Alexander},
  booktitle={2024 International Conference on Electrical, Computer and Energy Technologies (ICECET)},
  year={2024},
  organization={IEEE}
}

@article{sil_wei_26,
  title={The joint asymptotic distribution of entropy and complexity},
  author={Silbernagel, Angelika and Wei{\ss}, Christian H},
  journal={Chaos: An Interdisciplinary Journal of Nonlinear Science},
  volume={36},
  number={2},
  year={2026},
  publisher={AIP Publishing}
}

@article{sin_kel_11,
	author = {Mathieu Sinn and Karsten Keller},
	journal = {Computational Statistics \& Data Analysis},
	number = {4},
	pages = {1781--1790},
	title = {Estimation of ordinal pattern probabilities in {G}aussian processes with stationary increments},
	volume = {55},
	year = {2011}
}

@article{takahara87,
  title={Central limit theorems for integrated square error of nonparametric density estimators based on absolutely regular random sequences},
  author={Takahara, Hiroshi and Yoshihara, Ken-ichi},
  journal={Yokohama Mathematical Journal},
  volume={35},
  number={1\&2},
  pages={95--111},
  year={1987},
  publisher={Yokohama City University}
}

@article{wei_22,
  title={Non-parametric tests for serial dependence in time series based on asymptotic implementations of ordinal-pattern statistics},
  author={Wei{\ss}, Christian H.},
  journal={Chaos: An Interdisciplinary Journal of Nonlinear Science},
  volume={32},
  number={9},
  pages={093107},
  year={2022},
  publisher={AIP Publishing LLC}
}

@article{weis_mar_kel_mat_22,
  title={Non-parametric analysis of serial dependence in time series using ordinal patterns},
  author={Wei{\ss}, Christian H and Mar{\'\i}n, Manuel Ruiz and Keller, Karsten and Matilla-Garc{\'\i}a, Mariano},
  journal={Computational Statistics \& Data Analysis},
  volume={168},
  pages={107381},
  year={2022},
  publisher={Elsevier}
}

@article{wei_schn_23,
author = {Christian H. Wei{\ss} and Alexander Schnurr},
title = {Generalized ordinal patterns in discrete-valued time series: nonparametric testing for serial dependence},
journal = {Journal of Nonparametric Statistics},
volume = {36},
number = {3},
pages = {573--599},
year = {2024},
publisher = {Taylor \& Francis},
doi = {10.1080/10485252.2023.2231565},
}

@article{wendler2012,
  title={{U}-processes, {U}-quantile processes and generalized linear statistics of dependent data},
  author={Wendler, Martin},
  journal={Stochastic Processes and their Applications},
  volume={122},
  number={3},
  pages={787--807},
  year={2012},
  publisher={Elsevier}
}

@phdthesis{wooldridgethesis,
    author = {Wooldridge, Jeffrey M},
    title = {Asymptotic properties of econometric estimators},
    school = {University of California, San Diego},
    year = {1986}
}

@article{wooldridgewhite,
  title={Some invariance principles and central limit theorems for dependent heterogeneous processes},
  author={Wooldridge, Jeffrey M and White, Halbert},
  journal={Econometric theory},
  volume={4},
  number={2},
  pages={210--230},
  year={1988},
  publisher={Cambridge University Press}
}

@article{yoshihara,
  title={Limiting behavior of {U}-statistics for stationary, absolutely regular processes},
  author={Yoshihara, Kenichi},
  journal={Zeitschrift f{\"u}r Wahrscheinlichkeitstheorie und verwandte Gebiete},
  volume={35},
  number={3},
  pages={237--252},
  year={1976},
  publisher={Springer}
}
\bibliographystyle{apalike}

\appendix
\section{Weak Dependence Concepts}
\label{appendix: weak dependence concepts}
Appendix~\ref{appendix: weak dependence concepts} provides background on different concepts for short-range dependence. We cover some mixing conditions as well as the notion of $L_r$-near-epoch dependence. Furthermore, we provide a brief exposition of mixingales. All in all, we will restrict our attention to the material necessary for the proofs of Theorem~\ref{theorem: functional CLT} and~\ref{theorem: consistency result} provided in Appendix~\ref{appendix proof FCLT} and~\ref{appendix consistency result}, respectively.

This section mainly deals with double arrays of random variables $(Z_{nt})=(Z_{nt})_{n\in\bbn, t\in\bbz}$ and $(X_{nt})=(X_{nt})_{n\in\bbn, t\in\bbz}$, but everything can be broken down to sequences of random variables. 
Occasionally, we write $\norm{X}_r := (\bbe |X|^r)^{1/r}$ to denote the $L_r$-norm of an $\bbr$-valued random variable $X$, $r\in[1,\infty]$, with the essential supremum norm 
\[
    \norm{X}_\infty := \inf \{M \in\bbr_+ : |X|\leq M \text{ a.s.}\}
\]
as a special case. Moreover, we fix a way to describe the rate of convergence of a sequence $(c_k)=(c_k)_{k\in\bbn_0}$ of non-negative constants, be it mixing coefficients or approximating constants for example. 

\begin{definition}
    We say that $(c_k)$ is \emph{of size $-\lambda_0$} if $c_k = \mathcal{O}(k^{-\lambda})$ for some $\lambda>\lambda_0$.
\end{definition}

Note that if $(c_k)$ is of size $-\lambda_0$, then the summability criterion $\sum_{k=0}^\infty c_k^{1/\lambda_0} <\infty$ is satisfied (cf.\ \citealp[p.~210]{davidson}).

For any two sub-$\sigma$-fields $\mathcal{A}, \mathcal{B}\subset \mathcal{F}$, we define the following measures of dependence: 
\begin{align*}
    \alpha(\mathcal{A}, \mathcal{B}) &:= \sup_{A \in \mathcal{A}, B \in \mathcal{B}} |\bbp(A\cap B) - \bbp(A)\bbp(B)| \in [0,\tfrac{1}{4}], \\
    \phi(\mathcal{A}, \mathcal{B}) &:= \sup_{A \in \mathcal{A}, B \in \mathcal{B},\ \bbp(A)>0} |\bbp(B|A) -\bbp(B)| \in [0,1].
\end{align*}
Both are equal to $0$ if and only if $\mathcal{A}$ and $\mathcal{B}$ are independent. Denoting the absolute regularity coefficient by $\beta(\mathcal{A}, \mathcal{B})$, the following inequality is satisfied:
\[
    2\alpha(\mathcal{A}, \mathcal{B}) \leq \beta(\mathcal{A}, \mathcal{B}) \leq \phi(\mathcal{A}, \mathcal{B}),
\]
see \cite{bradley05}. 

Define $\mathcal{F}_{n,k}^l:= \sigma(Z_{nk}, \dots, Z_{nl})$ for all $k\leq l,\ k,l\in\bbz, n\in\bbn$. Defining the dependence coefficients by
\begin{align*}
    \alpha_k := \sup_{n\in\bbn} \sup_{t\in\bbz} \alpha(\mathcal{F}^t_{n,-\infty}, \mathcal{F}^\infty_{n,t+k}) \quad \text{and} \quad \phi_k := \sup_{n\in\bbn} \sup_{t\in\bbz} \phi(\mathcal{F}^t_{n,-\infty}, \mathcal{F}^\infty_{n,t+k})
\end{align*}
for each $k\in\bbn_0$, we say that $(Z_{nt})$ is \emph{strongly mixing} (or \emph{$\alpha$-mixing}) if $\alpha_k \to 0$ as $k\to\infty$, and \emph{uniformly mixing} (or \emph{$\phi$-mixing}) if $\phi_k \to 0$ as $k\to\infty$, respectively. 
For more details on strong mixing conditions, we refer the reader, e.g., to \citet{bradleybook}.

Mixing sequences have the serious drawback that a function of a mixing sequence which depends on an infinite number of lags may not be mixing itself. This leads to the idea of near-epoch dependence:

\begin{definition}
    We say that $(X_{nt})$ is \emph{$L_r$-near-epoch dependent ($L_r$-NED)} on $(Z_{nt})$ if there exists a sequence of non-negative approximating constants $(a_{r,k})_{k\in\bbn_0}$ with $a_{r,k}\to0$ as $k\to\infty$ and a double array of positive constants $(d_{nt})_{n,t\in\bbn}$ such that 
    \[
        \norm{X_{nt}-\bbe(X_{nt}|\mathcal{F}^{t+k}_{n,t-k})}_r \leq a_{r,k} d_{nt}.
    \]
    Similarly, we say that a sequence $(X_t)$ of random variables is $L_r$-NED on $(Z_t)$ if there exist sequences of non-negative constants $(a_{r,k})_{k\in\bbn_0}$ and positive constants $(d_t)_{t\in\bbn_0}$ such that $a_{r,k}\to0$ as $k\to\infty$ and 
    \[
        \norm{X_{t}-\bbe(X_{t}|\mathcal{F}^{t+k}_{t-k})}_r \leq a_{r,k} d_{t}.
    \]
\end{definition}

The idea is that even though $(X_{nt})$ might not have the same ``nice'' properties as $(Z_{nt})$ (e.g., mixing properties), it has these properties at least ``approximately'' as it depends almost entirely on the ``near epoch'' of $(Z_{nt})$, which often permits application of limit theorems. For a general background, we refer the reader to \citet[Chapter~17]{davidson} and the references therein. Also note the close relation of the $L_r$-near-epoch dependence concept to the concepts of $r$-approximating functionals (see \citealp{schn_sil_mar}) and near-epoch dependence in probability (see \citealp[Appendix~A]{deh_vog_wen_wie_17}).

According to \citet[Chapter~17]{davidson}, the usefulness of the $L_r$-NED concept is largely due to its connection to mixingales (see Proposition~\ref{prop: NED and mixingales}). These constitute a general class of processes for which limit theorems are known to be true. They capture the idea that there is a sequence of increasing sub-$\sigma$-fields $(\mathcal{F}_s)_{s\in\bbn}$ of $\mathcal{F}$ which contains more and more information about $X_t$ as $s$ increases (see \citealp[Chapter~16]{davidson}). Here, we state only the definition for double arrays as this is the only case needed in the remaining. For a throughout discussion of mixingales, see \citealp[Chapter~16]{davidson} and the references therein.

\begin{definition}
    Let $(X_{nt})$ and $(\mathcal{F}_{nt})=(\mathcal{F}_{nt})_{n\in\bbn, t\in\bbz}$ be double arrays such that $\mathcal{F}_{nt}$ is a sub-$\sigma$-algebra of $\mathcal{F}$ and $\mathcal{F}_{nt} \subset \mathcal{F}_{n,t+1}$ for all $n\in\bbn, t\in\bbz$. Let $(\psi_k)=(\psi_k)_{k\in\bbn_0}$ be a decreasing sequence of non-negative constants with $\psi_k \to 0$ as $k\to \infty$ and $(c_{nt})_{n,t\in\bbn}$ be a double array of positive constants. We call $(X_{nt})$ a \emph{mixingale} with respect to $(\mathcal{F}_{nt})$ if for all $n,t\in\bbn$ and $k\in\bbn_0$,
    \begin{enumerate}[label=(\roman*)]
        \item $\norm{\bbe(X_{nt}|\mathcal{F}_{n,t-k})}_2\leq \psi_k c_{nt}$, and
        \item $\norm{X_{nt}-\bbe(X_{nt}|\mathcal{F}_{n,t+k})}_2\leq \psi_{k+1} c_{nt}$.
    \end{enumerate}
\end{definition}

\section{Proof of Theorem~\ref{theorem: functional CLT}}
\label{appendix proof FCLT}

We follow the initial ideas of \citet{deh_vog_wen_wie_17} to verify the claim, that is, we have to check if the proof of \citet[Theorem~2.5]{deh_vog_wen_wie_17} allows for this altered set of assumptions. 

An essential tool for this proof will be the Hoeffding decomposition \eqref{eq: Hoeffding decomposition}. This way, we can write the sequential second-order U-process as
\[
     \frac{\lfloor{ns}\rfloor}{\sqrt{n}} (U_{\lfloor{ns}\rfloor}(h)-U) = \frac{2}{\sqrt{n}} \sum^{\lfloor{ns}\rfloor}_{i=1} h_1(X_i) + \frac{2}{\sqrt{n}(\lfloor{ns}\rfloor-1)} \sum_{1\leq i < j \leq \lfloor{ns}\rfloor} h_2(X_i,X_j)
\]
with $U= \bbe h(X,Y),\, h_1(x) = \bbe h(x,Y)-U$ and $h_2(x,y) = h(x,y) - h_1(x) - h_1(y) - U$, and $X, Y$ are independent copies of $X_0$.
\citet{deh_vog_wen_wie_17} use Lemma~A.2 from the same paper to show that the sequence $(h_1(X_t))_{t\in\bbn}$ is $L_2$-NED with approximating constants $a_{2,k}=\mathcal{O}(k^{-3})$, allowing them to apply \citet[Corollary~3.2]{wooldridgewhite}. From this it follows that the linear part $(\tfrac{2}{\sqrt{n}} \sum^{\lfloor{ns}\rfloor}_{i=1} h_1(X_i))_{s\in[0,1]}$ converges weakly to a Brownian motion with variance $4\sigma^2$. For the second summand, they use \citet[Lemma~D.6]{deh_vog_wen_wie_17}, which implies 
\[
    \abs{\frac{1}{n} \sum_{1\leq i < j \leq n} h_2(X_i, X_j)} \leq C n^{1/4} \log^2(n) \quad \text{ a.s.},
\]
and hence, 
\[
    \sup_{s\in[0,1]} \frac{1}{\sqrt{n} \lfloor{ns}\rfloor} \sum_{1\leq i < j \leq \lfloor{ns}\rfloor} h_2(X_i, X_j) \leq C n^{-1/4} \log^2(n) \to 0 \quad \text{ a.s.\ as } n \to \infty,
\]
i.e., the degenerate part is asymptotically negligible. Then, the assertion follows from Slutsky's theorem. We prove our claim by establishing counterparts of the respective results suitable under our assumptions, that is, Lemma~\ref{lemma: A.2} as a counterpart to \citet[Lemma~A.2]{deh_vog_wen_wie_17}, Lemma~\ref{lemma: D.6} as a counterpart to \citet[Lemma~D.6]{deh_vog_wen_wie_17} and Corollary~\ref{corollary: 3.2 WW} a counterpart to \citet[Corollary~3.2]{wooldridgewhite}. The proof of \citet[Lemma~D.6]{deh_vog_wen_wie_17} builds on \citet[Lemma~D.2--D.5]{deh_vog_wen_wie_17}, which we need to check as well. We begin by considering the lemmas of \citet{deh_vog_wen_wie_17}.

\subsection{Auxiliary Lemmas}
Considering the proofs of Lemma~A.2 and Lemmas~D.2 of \citet{deh_vog_wen_wie_17} with regard to our modified set of assumptions, we see that we can obtain the desired results if the well-known H\"older's inequality
\[
    \bbe |XY| \leq \norm{X}_p \cdot \norm{Y}_q \qquad \text{with } p,q\in[1,\infty] \text{ such that } \tfrac{1}{p}+\tfrac{1}{q}=1
\]
(provided the respective moments exist) is used with $p=\infty$ and $q=1$ (with convention $\tfrac{1}{\infty}=0$) instead of $p=\tfrac{2+\delta}{2}$ and $q=\tfrac{2+\delta}{\delta}$. This way, we obtain the following two modified lemmas.

\begin{lemma}
    \label{lemma: A.2}
    Let $(X_t)$ be $\bbp$-NED on $(Z_t)$ with $a_k\Phi(s_k)=\mathcal{O}(s_k)$. Let $h$ be a U-statistic kernel such that $\norm{h(X_0, X_t)}_\infty<M$ for all $t\in\bbn$ and let $h$ satisfy the variation condition with respect to the distribution of $X_0$, i.e.\ Assumption~\ref{assumption 2.4}. Then, the sequence $(h_1(X_t))_{t\in\bbz}$ is $L_2$-NED on $(Z_t)$ with approximating constants $a_{2,k}=\mathcal{O}(s_k^{1/2})$.
\end{lemma}

\begin{lemma}
    \label{lemma: D.2}
    Let $(X_t)$ be $\bbp$-NED of an absolutely regular sequence $(Z_t)$ and $h$ be a kernel such that Assumptions~\ref{assumption 2.3} and \ref{assumption 2.4} hold. Then, there is a constant $C>0$ such that for $i,k,l\in\bbn, \varepsilon>0$ it holds
    \[
        \norm{h_2(X_i,X_{i+k+2l})-h_2(X_{i,l},X_{i+k+2l,l})}_2 \leq C (\sqrt{\varepsilon} + a_l \Phi(\varepsilon) + \beta_k),
    \]
    where $X_{i,l}=f_l(Z_{i-l},\dots, Z_{i+l})$ denotes the approximation of the random variable $X_i$, see Definition~\ref{definition: P-NED}~(ii).
\end{lemma}

Let $(\tilde{Z}_t)$ be an independent copy of the sequence $(Z_t)$ and let $\tilde{X}_{i,l}=f_l(\tilde{Z}_{i-l}, \dots, \tilde{Z}_{i+l})$. The Hoeffding decomposition of $h$ with respect to the approximations $X_{i,l}=f_l(Z_{i-l},\dots, Z_{i+l})$ is given by
\begin{equation*}
    U_l = \bbe\, h(X_{0,l},\tilde{X}_{0,l}), \quad 
    h_{1,l}(x)=\bbe\, h(x,\tilde{X}_{0,l})-U_l, \quad h_{2,l}(x,y)=h(x,y)-h_{1,l}(x)-h_{1,l}(y)-U_l.
\end{equation*}

\begin{lemma}
    \label{lemma: D.3 D.4}
    Under Assumptions~\ref{assumption 2.2}, \ref{assumption 2.3} and \ref{assumption 2.4}, we have for $n_1<n_2\leq n$ that there is a constant $C>0$ such that
    \begin{enumerate}[label=(\roman*)]
        \item $\norm{\sum_{\substack{1\leq i < j \\ n_1<j\leq n_2}} h_2(X_i,X_j)-h_2(X_{i,l}, X_{j,l})}_2 \leq C (n_2-n_1) n^{1/4}$ and
        \item $\norm{\sum_{\substack{1\leq i < j \\ n_1<j\leq n_2}} h_{2,l}(X_{i,l},X_{j,l})-h_2(X_{i,l}, X_{j,l})}_2 \leq C (n_2-n_1) n^{1/4}$.
    \end{enumerate}
\end{lemma}

The two assertions of Lemma~\ref{lemma: D.3 D.4} can be proven along the lines of Lemma~D.3 and D.4 in \citet{deh_vog_wen_wie_17} by simply employing Lemma~\ref{lemma: D.2} instead of \citet[Lemma~D.2]{deh_vog_wen_wie_17}.

The next lemma constitutes the analog of \citet[Lemma~D.5]{deh_vog_wen_wie_17}. It can be proven by using \citet[Lemma~1]{takahara87} which constitutes the bounded-kernel version of \citet[Lemma~1]{yoshihara}.

\begin{lemma}
    \label{lemma: D.5}
    Under Assumptions~\ref{assumption 2.2}, \ref{assumption 2.3} and \ref{assumption 2.4}, we have for $n_1<n_2\leq n$ that there is a constant $C>0$ such that
    \[
        \bbe\brackets{\sum_{\substack{1\leq i < j\\n_1<j\leq n_2}} h_{2,l}(X_{i,l},X_{j,l})}^2 \leq C (n_2-n_1)n l^2.
    \]
\end{lemma}

Lastly, we state the version of \citet[Lemma~D.6]{deh_vog_wen_wie_17} for bounded kernels. It is easy to check that the proof remains mainly the same, the only change being that we use Lemma~\ref{lemma: D.3 D.4} and~\ref{lemma: D.5} instead of their counterparts Lemma~D.3, D.4 and D.5 of \citet{deh_vog_wen_wie_17}.

\begin{lemma}
    \label{lemma: D.6}
    Under Assumptions~\ref{assumption 2.2}, \ref{assumption 2.3} and \ref{assumption 2.4}, there is a constant $C>0$ such that
    \begin{enumerate}[label=(\roman*)]
        \item $\norm{\max_{n\leq2^k} \sum_{1\leq i < j \leq n} h_2(X_i,X_j)}_2\leq C 2^{5k/4} k$ and 
        \item $\sum_{1\leq i < j \leq n} h_2(X_i,X_j)\leq \mathcal{O}(n^{5/4} \log^2(n))$ almost surely.
    \end{enumerate}
\end{lemma}

\subsection{An Invariance Principle for Dependent Heterogeneous Processes}

Here, we consider \citet[Theorem~2.11]{wooldridgewhite}, which is an invariance principle for doubly indexed arrays of possibly dependent stochastic processes which may exhibit heterogeneity and/or trending moments. From this, the central limit theorem stated in \citet[Corollary~3.2]{wooldridgewhite} follows as a corollary.
In this section, we prove versions of the respective results which include almost surely bounded random double arrays (that is, we check whether the case $r=\infty$ in the remainder of this section is covered), which is interesting in its own right. For the readers' convenience, first we state \citet[Theorem~2.11]{wooldridgewhite} in the desired generality by explicitly including the case $r=\infty$.

\begin{theorem}[cf.\ Theorem~2.11 of \citealp{wooldridgewhite}]
\label{theorem: 2.11}
    Let $(X_{nt})$ be a double array of $\bbr$-valued random variables defined on the same probability space, and define $W_n(a) := \sum^{k_n(a)}_{t=1} X_{nt}$ for $a\in[0,1]$, where $k_n(\cdot) : [0,1] \to \bbn_0$ is a non-decreasing right-continuous function with $k_n(0)=0$ for all $n\in\bbn$ and $k_n(b) - k_n(a) \to \infty$ as $n\to\infty$ for all $0\leq a < b \leq 1$. Moreover, suppose that the following conditions are satisfied:
    \begin{enumerate}[label=(\roman*)]
        \item For $2\leq r\leq \infty, \norm{X_{nt}}_r<M<\infty$ and $\bbe X_{nt}=0$ for all $n,t\in\bbn$,
        \item $(X_{nt})$ is $L_2$-near-epoch dependent on an array $(Z_{nt})$ with constants $(a_{2,k})_{k\in\bbn_0}$ of size $-\gamma$, $\tfrac{1}{2}\leq\gamma<1$, and $\max_{1 \leq t \leq k_n(1)} d_{nt} = \mathcal{O}(k_n(1)^{\gamma-1})$,
        \item $(Z_{nt})_{n\in\bbn, t\in\bbz}$ is uniformly mixing with coefficients of size $-r/2(r-1)$ or strongly mixing with coefficients of size $-r/(r-2), r>2$,
        \item $(X_{nt}^2/c_{nt}^2)_{n,t\in\bbn}$ is uniformly integrable where
        $c_{nt}\geq \max\{\norm{X_{nt}}_r, d_{nt}\}$ for $n,t\in\bbn$, and
        \item $\sup_{\substack{0<\delta\leq1-a\\ 0 \leq a < 1}} \limsup_{n\to\infty} \delta^{-1} \sum^{k_n(a+\delta)}_{t=k_n(a)} c_{nt}^2 < \infty$.
    \end{enumerate}
    Then, $(W_n)=(W_n)_{n\in\bbn}$ is tight in the Skorohod topology on $D[0,1]$ and any weak limit process is almost surely continuous. If additionally for each $a\in[0,1]$, $\bbe(W_n^2(a))\to a$ as $n\to\infty$, then $W_n \xrightarrow{d} W$, where $W$ denotes a standard Brownian motion on $D[0,1]$, and moreover, $\sum^{k_n(1)}_{t=1} X_{nt} \xrightarrow{d} N(0,1)$.
\end{theorem}

The proof of \citet[Theorem~2.11]{wooldridgewhite} uses their Corollary~2.7, Proposition~2.9 and Lemma~2.10 to verify the conditions of \citet[Theorem~2.1]{wooldridgewhite} of which only \citet[Proposition~2.9]{wooldridgewhite} and \citet[Lemma~2.10]{wooldridgewhite} are affected by the change in assumptions. With regard to the proposition, the authors state that the proof is along the lines of \citet[Theorem~3.1]{mcleish75}. In fact, however, \citet{mcleish75} does not exclude the case $r=\infty$ in his proof, but even explicitly mentions it. Therefore, this case cannot be ruled out here either, and we state the result in the applicable generality.

\begin{proposition}[cf.\ Proposition~2.9 of \citealp{wooldridgewhite}]
\label{prop: NED and mixingales}
    Let $(Z_{nt})$ and $(X_{nt})$ be random double arrays defined on the same probability space. Suppose that
    \begin{enumerate}[label=(\roman*)]
        \item for some $2\leq r \leq \infty$, $\norm{X_{nt}}_r<M< \infty$ and $\bbe X_{nt}=0$ for all $n,t\in\bbn$,
        \item $(X_{nt})$ is $L_2$-NED on $(Z_{nt})$ with constants $(a_{2,k})$ of size $-\tfrac{1}{2}$, and
        \item $(Z_{nt})$ is either uniformly mixing with coefficients $(\phi_k)$ of size $-r/2(r-1)$ or strongly mixing with coefficients $(\alpha_k)$ of size $-r/(r-2), r>2$.
    \end{enumerate}
    Let $\mathcal{F}_{nt}:=\mathcal{A}^t_{n,-\infty}$ and $c_{nt}\geq\max\{\norm{X_{nt}}_r,d_{nt}\}$. Then $(X_{nt}, \mathcal{F}_{nt})$ is a mixingale with coefficients $(\psi_k)$ given by either
    \[
        \psi_k = 2\phi_{[k/2]}^{1-1/r}+a_{2,[k/2]} \qquad \text{or} \qquad \psi_k = 5\alpha^{1/2-1/r}_{[k/2]}+a_{2,[k/2]}
    \]
    of size $-1/2$, and constants $(c_{nt})$. Moreover, if (i) and (iii) hold with $r>2$, then $(X_{nt}^2/c_{nt}^2)$ is uniformly integrable.
\end{proposition}

In other words, this result provides conditions under which $L_2$-NED functions of mixing processes constitute mixingales.

What remains to check is the validity of \citet[Lemma~2.10]{wooldridgewhite} in the modified setting. We state the desired result for ease of reference:

\begin{lemma}[cf.\ Lemma~2.10 of \citealp{wooldridgewhite}]
\label{lemma: 2.10}
    Let $(X_{nt})$ be a double array of $\bbr$-valued random variables defined on the same probability space, and define $W_n(a) := \sum^{k_n(a)}_{t=1} X_{nt}$ for $a\in[0,1]$, where $k_n(\cdot) : [0,1] \to \bbn_0$ is a non-decreasing right-continuous function with $k_n(0)=0$ for all $n\in\bbn$ and $k_n(b) - k_n(a) \to \infty$ as $n\to\infty$ for all $0\leq a < b \leq 1$. If, moreover, Conditions~(i)--(v) of Theorem~\ref{theorem: 2.11} are satisfied, then $(W_n)_{n\in\bbn}$ has asymptotically independent increments, i.e., for all $0 \leq a_1 \leq b_1 < a_2 \leq b_2 < \dots < a_k \leq b_k \leq 1$, $k \in \bbn$, and Borel sets $B_1, \dots, B_k \in \mathcal{B}(\bbr)$,
    \[
        \bbp(W_n(b_i)-W_n(a_i) \in B_i, i=1, \dots, k) - \prod^k_{i=1} \bbp(W_n(b_i)-W_n(a_i) \in B_i) \to 0 \quad \text{as } n \to \infty.
    \]
\end{lemma}

The proof can be found in \citet{wooldridgethesis}. However, as the corresponding theorem there (Theorem~3.11) differs slightly from the one stated by \citet{wooldridgewhite}, the proof can only be found scattered throughout Chapter~3 (Proof of Lemma~3.11 and Corollary~4.1, as well as some preliminary remarks at the beginning of the chapter). For the readers' convenience, we present it here in a unified and comprehensive way.

Before we get into the details of the proof, we state two auxiliary results.

\begin{lemma}[Lemma~A.3 of \citealp{wooldridgethesis}]
\label{lemma: A.3 wooldridge}
    Let $V_{ni}, Y_{ni}$ and $Y_i$, $i=1, \dots, k$, be random variables defined on the same probability space such that 
    \begin{enumerate}[label=(\roman*)]
        \item $V_{ni}-Y_{ni} \xrightarrow{\bbp} 0,\ i=1, \dots, k$,
        \item $Y_{ni} \xrightarrow{d} Y_i,\ i=1, \dots, k$, and
        \item for any Borel sets $A_i \in \mathcal{B}(\bbr)$, $i=1, \dots, k$, it holds
        \[
            \bbp\Bigl(\bigcap^k_{i=1} (V_{ni}\in B_i)\Bigr) - \prod^k_{i=1} \bbp(V_{ni}\in A_i) \rightarrow 0 \quad \text{as } n \to \infty.
        \]
    \end{enumerate}
    Then for all $Y_i$-continuity sets $B_i\in \mathcal{B}(\bbr)$
    \[
        \bbp\Bigl(\bigcap^k_{i=1} Y_{ni}\in B_i)\Bigr) - \prod^k_{i=1} \bbp(Y_{ni}\in A_i) \rightarrow 0 \quad \text{as } n \to \infty.
    \]
\end{lemma}

The next result gives conditions which imply weak convergence of probability measures. It will be useful for verifying Condition~(ii) of Lemma~\ref{lemma: A.3 wooldridge}.

\begin{theorem}[Theorem~2.3 of \citealp{billingsley}]
\label{theorem: billingsley}
    Let $(\mu_n)_{n\in\bbn}$ and $\mu$ denote probability measures defined on the same measurable metric space. Then $\mu_n \xrightarrow{w} \mu$ if, and only if for each subsequence $(\mu^\prime_n)_{n\in\bbn}$ of $(\mu_n)_{n\in\bbn}$ there exists a further subsequence $(\mu^{\prime \prime}_n)_{n\in\bbn}$ such that 
    \[
        \mu^{\prime\prime}_n \xrightarrow{w} \mu.
    \]
\end{theorem}

\begin{proof}[Proof of Lemma~\ref{lemma: 2.10}]
    For notational convenience, we only consider intervals $(0,t_1)$ and $(t_2,t_3)$ with $0<t_1\leq t_2\leq t_3\leq 1$ for increments. The extension to more coordinates is straightforward. Define
    \[
        U_n:=\bbe(W_n(t_1)|\mathcal{F}^{k_n(t_1)}_{n,-\infty}) \quad \text{and} \quad V_n := \bbe(W_n(t_3)-W_n(t_2)| \mathcal{F}^{\infty}_{n,k_n(t_2)}).
    \]
    Then, 
    \[
        W_n(t_1) - U_n = \sum^{k_n(t_1)}_{t=1} X_{nt} - \bbe(X_{nt}|\mathcal{F}^{k_n(t_1)}_{n,-\infty}).
    \]
    Since $\mathcal{F}^{k_n(t_1)}_{n,-\infty}=\mathcal{F}^{t+(k_n(t_1)-t)}_{n,-\infty}$, by application of Minkowski's inequality and Theorem~10.28 of \citet{davidson} we obtain
    \begin{align*}
        \norm{U_n-W_n(t_1)}_2 
        &\leq \sum^{k_n(t_1)}_{t=1} \norm{X_{nt} - \bbe(X_{nt}|\mathcal{F}^{k_n(t_1)}_{n,1})}_2 \\
        &\leq \sum^{k_n(t_1)}_{t=1} \norm{X_{nt} - \bbe(X_{nt}|\mathcal{F}^{t+(k_n(t_1)-t)}_{n,t-(k_n(t_1)-t)})}_2 \\
        &\leq \sum^{k_n(t_1)}_{t=1} a_{2,k_n(t_1)-t} \cdot d_{nt}.
    \end{align*}
    Defining $m_n:= \max\{d_{nt} : 1 \leq t \leq k_n(t_1)\}$ yields
    \[
        \sum^{k_n(t_1)}_{t=1} a_{2,k_n(t_1)-t} \cdot d_{nt} \leq \sum^{k_n(t_1)}_{t=1} a_{2,k_n(t_1)-t} \cdot m_n = (k_n(t_1)^{1-\gamma} \cdot m_n) \cdot k_n(t_1)^{\gamma-1} \sum^{k_n(t_1)-1}_{t=0} a_{2,t}.
    \]
    As the approximating constants $(a_{2,k})_k$ are of size $-\gamma$, there is a $\lambda>\gamma\geq \tfrac{1}{2}$, a constant $C>0$ and a $t_0 \in \mathbb{N}_0$ such that $a_{2,k}\leq C t^{-\lambda}$ for all $t\geq t_0$ (recall that $a_{2,k}$ is non-negative). Consequently, 
    \[
        \sum^{\infty}_{t=1} t^{\gamma-1} \cdot a_{2,t} \leq C \sum^\infty_{t=t_0} t^{-(\lambda+1-\gamma)} + \sum^{t_0-1}_{t=1} t^{\gamma-1} a_{2,t}  < \infty, 
    \]
    since $\lambda-\gamma>0$. Hence, $k_n(t_1)^{\gamma-1} \sum^{k_n(t_1)-1}_{t=0} a_{2,t} \to 0$ as $n \to \infty$ by Kronecker's lemma. Since $m_n=\mathcal{O}(k_n(t_1)^{\gamma-1})$ by Assumption~(ii), it follows that $\sum^{k_n(t_1)}_{t=1} a_{2,k_n(t_1)-t} \cdot d_{nt} \to 0$ as $n\to\infty$. So $\norm{W_n(t_1)-U_n}_2 \to 0$ as $n\to \infty$ and therefore, $W_n(t_1)-U_n \xrightarrow{\bbp}0$ as $n\to\infty$. This is Condition~(i) of Lemma~\ref{lemma: A.3 wooldridge}. 
    Similarly, we can show $\norm{(W_n(t_3)-W_n(t_2)) - V_n}_2 \to 0$ as $n \to \infty$, so $(W_n(t_3)-W_n(t_2)) - V_n \xrightarrow{\bbp} 0$ as $n\to \infty$.

    On the other hand, for any Borel sets $B_1$ and $B_2$, 
    \[
        U_n^{-1}(B_1) \in \mathcal{F}^{k_n(t_1)}_{n,-\infty} \quad \text{and} \quad V_n^{-1}(B_2) \in \mathcal{F}^\infty_{n,k_n(t_2)},
    \]
    so
    \begin{align*}
        |\bbp(U_n\in B_1, &V_n \in B_2) - \bbp(U_n\in B_1) \cdot \bbp(V_n \in B_2)| \\
        &= |\bbp(U_n^{-1}(B_1), V_n^{-1}(B_2)) - \bbp(U_n^{-1}(B_1))\cdot \bbp(V_n^{-1}(B_2))| \\
        &\leq \alpha_{k_n(t_2)-k_n(t_1)},
    \end{align*}
    where $\alpha_k$ denotes the strong mixing coefficients. (If the array is supposed to be uniformly mixing instead, then we replace $\alpha_{k_n(t_2)-k_n(t_1)}$ with $\phi_{k_n(t_2)-k_n(t_1)}$ as uniform mixing implies strong mixing.) By assumption, $k_n(t_2)-k_n(t_1) \to \infty$ as $n\to\infty$ for any $0\leq t_1 < t_2 \leq 1$. Therefore, the strong mixing assumption (or uniform mixing assumption, respectively) implies 
    \[
        |\bbp(U_n\in B_1, V_n \in B_2) - \bbp(U_n\in B_1) \cdot \bbp(V_n \in B_2)| \to 0 \quad \text{as } n \to \infty,
    \]
    which corresponds to Condition~(iii) of Lemma~\ref{lemma: A.3 wooldridge}.

    By Corollary~2.7 of \cite{wooldridgewhite}, $(W_n)$ is tight. Then, Prohorov's theorem implies that each subsequence $(W^\prime_n)$ contains a further subsequence $(W^{\prime\prime}_n)$ such that $W^{\prime\prime}_n \to W$ as $n\to \infty$. Hence, from Theorem~\ref{theorem: billingsley} it follows that $W_n \to W$ as $n\to \infty$. Therefore, all conditions of Lemma~\ref{lemma: A.3 wooldridge} are satisfied and we conclude that $(W_n)$ has asymptotically independent increments.
\end{proof}

Similar to \citet{wooldridgewhite}, we obtain the following corollary as a special case of Theorem~\ref{theorem: 2.11} for models where the index $n$ on $X_{nt}$ and $Z_{nt}$ is not needed. 

\begin{corollary}
\label{corollary: 3.2 WW}
    Let $(X_t)$ be a sequence of $\bbr$-valued random variables defined on the same probability space and suppose $\sigma_n^2 := \Var(\sum^n_{t=1}X_t)$ is such that $(\sigma_n^{-2})$ is $\mathcal{O}(n^{-1})$. For $a\in[0,1]$, we define $W_n(a):= \sigma_n^{-1} \sum^{\lfloor na\rfloor}_{t=1} X_t$. Suppose that 
    \begin{enumerate}[label=(\roman*)]
        \item for some $2\leq r \leq \infty$, $\norm{X_{t}}_r<M< \infty$ and $\bbe X_{t}=0$ for all $t\in\bbn$,
        \item $(X_{t})$ is $L_2$-NED on $(Z_{t})$ with constants $(a_{2,k})$ of size $-\tfrac{1}{2}$ and $d_{t}\equiv1$,
        \item $(Z_{t})$ is either uniformly mixing with coefficients $(\phi_k)$ of size $-r/2(r-1)$ or strongly mixing with coefficients $(\alpha_k)$ of size $-r/(r-2)$, $r>2$, and
        \item $c_{nt}=\sigma_n^{-1} \max\{1,\norm{X_t}_r\}$.
    \end{enumerate}
    Then $(W_n)$ is tight in the Skorohod topology on $D[0,1]$ and any weak limit process is almost surely continuous. If additionally $\sigma^2_n/n\to\sigma_0^2>0$ as $n\to\infty$, then $W_n \xrightarrow{d} W$. Furthermore, $\sigma^{-1}_n \sum^n_{t=1} X_t \xrightarrow{d} N(0,1)$.
\end{corollary}

\begin{proof}
    The validity of most of the assumptions of Theorem~\ref{theorem: 2.11} is immediate. Therefore, we only provide the proofs for Assumption~(v) and $\bbe(W_n^2(a))\to a$ for each $a\in[0,1]$ as $n\to\infty$, respectively. Define $k_n(a):= \lfloor na\rfloor$ and let $0<\delta\leq 1-a$. From $\sigma_n^{-2}=\mathcal{O}(n^{-1})$, we see that
    \begin{align*}
        \delta^{-1} \sigma_n^{-2} \sum^{\lfloor n(a+\delta)\rfloor}_{t=\lfloor na\rfloor} \max\{1, \norm{X_t}_r^2\} 
        &\leq \delta^{-1} \sigma_n^{-2} \max\{1, \norm{X_t}_r^2\} (n\delta+1) \\
        &= \sigma_n^{-2} \max\{1, \norm{X_t}_r^2\} (n+\tfrac{1}{\delta}) = \mathcal{O}(1)+\mathcal{O}(\tfrac{1}{n\delta}),
    \end{align*}
    which leads to 
    \[
        \limsup_{n\to\infty} \delta^{-1} \sum^{\lfloor n(a+\delta)\rfloor}_{t=\lfloor na\rfloor} c_{nt}^2 
        \leq \limsup_{n\to\infty} \mathcal{O}(1)+\mathcal{O}(\tfrac{1}{n\delta}) = C + 0 < \infty
    \]
    for a constant $C>0$ independent of $\delta$ and $a$. This proves (v). Let $a\in[0,1]$ be fixed. The second claim follows directly from $\sigma^2_n/n\to\sigma_0^2>0$ as
    \[
        \bbe(W_n^2(a)) = \sigma_n^{-2}\cdot \bbe\left(\biggl(\sum^{\lfloor na\rfloor}_{t=1} X_t\biggr)^2\right) = \frac{n}{\sigma_n^{2}} \cdot \frac{\sigma_{\lfloor na\rfloor}^2}{n} \approx \frac{n}{\sigma_n^{2}} \cdot \frac{\sigma_{\lfloor na\rfloor}^2}{\lfloor na\rfloor} \cdot a \rightarrow \sigma_0^{-2} \cdot \sigma_0^2 \cdot a = a.
    \]
\end{proof}

\section{Proof of Theorem~\ref{theorem: consistency result}}
\label{appendix consistency result}

To verify the claim, we need to examine whether the proof of \citet[Theorem~2.7]{deh_vog_wen_wie_17} holds for such a case. \citet{deh_vog_wen_wie_17} have shown that the estimator can be written as
\begin{align*}
    \hat{\sigma}_n^2 &= \sum^{n-1}_{r=-(n-1)} \kappa\left({|r|}/{b_n}\right) \frac{1}{n} \sum^{n-|r|}_{i=1} \hat{h}_1(X_i) \hat{h}_1(X_{i+|r|}) \\
    &= \sum^{n-1}_{r=-(n-1)} \kappa\left({|r|}/{b_n}\right) \frac{1}{n} \sum^{n-|r|}_{i=1} {h}_1(X_i) {h}_1(X_{i+|r|}) \\
    &\qquad - \sum^{n-1}_{r=-(n-1)} \frac{1}{n} \sum^{n-|r|}_{i=1} \left({h}_1(X_i) {h}_1(X_{i+|r|}) - \hat{h}_1(X_i) \hat{h}_1(X_{i+|r|})\right) \kappa\left({|r|}/{b_n}\right).
\end{align*}
Then, the authors have shown that the first summand converges to the long-run variance $\sigma^2=\sum^\infty_{k=-\infty} \Cov(h_1(X_0), h_1(X_k))$ by application of \citet[Theorem~2.1]{dejongdavidson}, and that the second part converges to $0$ by \citet[Lemma~D.9]{deh_vog_wen_wie_17}. The latter is based, in turn, on several other auxiliary lemmas. Therefore, we have to check if the applied theorems are valid in the desired generality. We will obtain Lemma~\ref{lemma: D.9} as a counterpart to \citet[Lemma~D.9]{deh_vog_wen_wie_17}, and Theorem~\ref{theorem: dejondavidson} as a counterpart to \citet[Theorem~2.1]{dejongdavidson}.
Again, we start with the proof of the auxiliary lemmas.

\subsection{Auxiliary Lemmas}
We begin with the counterpart of \citet[Lemma~D.7]{deh_vog_wen_wie_17}.

\begin{lemma}
\label{lemma: D.7}
    Under Assumptions~\ref{assumption 2.2}, \ref{assumption 2.3} and~\ref{assumption 2.4}, we have for any constants $(c_i)_{i\in\bbn}$
    \[
        \bbe\brackets{\sum^n_{i=1} h_1(X_i)\,c_i}^2 \leq C n \brackets{\max_{1\leq i \leq n} |c_i|}^2
    \]
    for some constant $C>0$.
\end{lemma}

The proof follows the ideas of the original proof in \cite{deh_vog_wen_wie_17}.

\begin{proof}
    By Lemma~\ref{lemma: A.2}, the process $(h_1(X_t))_{t\in\bbz}$ is $L_2$-NED with approximation constants $a_{k,2}=\mathcal{O}(k^{-3})$. Recall that $\mathcal{F}^l_k$ denotes the $\sigma$-algebra generated by $Z_k, \dots, Z_l$, $k\leq l$. Then, we obtain the following bound for mixed second moments:
    \begin{align*}
        |\bbe\, h_1(X_t) h_1(X_{t+k})|
        &\leq \abs{\bbe\brackets{\bbe(h_1(X_t)|\mathcal{F}^{t+l}_{t-l}) \cdot \bbe(h_1(X_{t+k})|\mathcal{F}^{t+k+l}_{t+k-l})}} \\
        &\hspace{10mm} + \abs{\bbe\brackets{h_1(X_t) \cdot\brackets{h_1(X_{t+k})-\bbe(h_1(X_{t+k})|\mathcal{F}^{t+k+l}_{t+k-l})}}} \\
        &\hspace{10mm} + \abs{\bbe\brackets{\bbe(h_1(X_{t+k})|\mathcal{F}^{t+k+l}_{t+k-l})\cdot\brackets{h_1(X_t) - \bbe(h_1(X_t)|\mathcal{F}^{t+l}_{t-l})}}} \\
        &\leq 4 \norm{\bbe(h_1(X_t)|\mathcal{F}^{t+l}_{t-l})}_\infty^2 \beta_{k-2l} \\
        &\hspace{10mm} + 2 \norm{h_1(X_t)}_2 \cdot \norm{h_1(X_{t+k})-\bbe(h_1(X_{t+k})|\mathcal{F}^{t+k+l}_{t+k-l})}_2 \\
        &\leq C (a_{2,l}+\beta_l),
    \end{align*}
    where we have used \citet[Theorem~17.2.1]{ibragimovlinnik} as well as H\"older's inequality to establish the second inequality, and set $l=\floor{k/3}$. Recall that the strong mixing coefficients are bounded by the $\beta$-mixing coefficients. Now it follows
    \begin{align*}
        \bbe\brackets{\sum^n_{i=1} h_1(X_i)\,c_i}^2
        &\leq \sum^n_{i,j=1} |\bbe h_1(X_i) h_1(X_j)| \cdot |c_i| \cdot |c_j| \\
        &\leq \brackets{\max_{1\leq i \leq n} |c_i|}^2 \sum^n_{i,j=1} |\bbe\, h_1(X_i) h_1(X_j)| \\
        &\leq C n \brackets{\max_{1\leq i \leq n} |c_i|}^2 \sum^n_{k=0} |\bbe\, h_1(X_0) h_1(X_k)| \\
        &\leq C n \brackets{\max_{1\leq i \leq n} |c_i|}^2 \sum^{\floor{n/3}}_{l=0} (a_{2,l}+\beta_l) \leq C n \brackets{\max_{1\leq i \leq n} |c_i|}^2
    \end{align*}
    by Assumption~\ref{assumption 2.2} and $a_{2,k}=\mathcal{O}(k^{-3})$.
\end{proof}

The results corresponding to Lemma~D.8 and D.9 (here Lemma~\ref{lemma: D.8} and~\ref{lemma: D.9}) can be obtained by replacing Lemma~D.2 -- D.5 and Lemma~D.7 and D.8 in the proofs established by \cite{deh_vog_wen_wie_17} with their respective counterparts Lemma~\ref{lemma: D.2}--\ref{lemma: D.5} and Lemma~\ref{lemma: D.7} and~\ref{lemma: D.8}.

\begin{lemma}
    \label{lemma: D.8}
    Under Assumptions~\ref{assumption 2.2}, \ref{assumption 2.3} and~\ref{assumption 2.4}, we have for any constants $(c_{ij})_{i,j\in\bbn}$
    \[
        \abs{\bbe \sum^n_{j_1,j_2,j_3,j_4=1} h_2(X_{j_1},X_{j_2}) h_2(X_{j_3},X_{j_4}) c_{j_1 j_3}} \leq C n^{5/2} \max_{1\leq i,j \leq n} |c_{ij}|
    \]
    for some constant $C>0$.
\end{lemma}

\begin{lemma}
    \label{lemma: D.9}
    Under Assumptions~\ref{assumption 2.2}, \ref{assumption 2.3}, \ref{assumption 2.4} and~\ref{assumption long-run variance}, we have 
    \[
        \bbe \abs{\sum^n_{r=-n} \frac{1}{n} \sum^{n-|r|}_{i=1} \brackets{h_1(X_i) h_1(X_{i+|r|}) - \hat{h}_1(X_i) \hat{h}_1(X_{i+|r|})}\kappa(|r|/b_n)} \to 0 \quad \text{as } n \to \infty.
    \]
\end{lemma}

\subsection{Consistency of Kernel Estimators of Heteroscedastic and Autocorrelated Covariances Matrices}

\citet{dejongdavidson} have derived conditions for the consistency of kernel estimators of the covariance matrix of a weighted sum of vectors of dependent heterogeneous random variables. There, the weak dependence is characterized by near-epoch dependence on either a strongly mixing or uniformly mixing process. 
For a comprehensive survey on long-run variance estimation for time series, we refer the reader to \citet{hirukawa_23}.

We state \citet[Theorem~2.1]{dejongdavidson} in the desired generality by including the case $r=\infty$. Let $(X_{nt})$ denote a random array. For convenience, we define
\[
    \Omega_n = \sum^n_{t=1} \sum^n_{s=1} \bbe(X_{nt} X_{ns}) \qquad \text{and} \qquad
    \hat{\Omega}_n := \sum^n_{t=1} \sum^n_{s=1} X_{nt} X_{ns} \,\kappa((t-s)/b_n),
\]
where $\kappa(\cdot)$ is a kernel function and the bandwidth $b_n$ is an increasing function of $n$.

\begin{theorem}
\label{theorem: dejondavidson}
    Let $(X_{nt})$ be an $L_2$-NED array of size $-1/2$ on a strongly mixing (resp.\ uniformly mixing) random array $(Z_{nt})$ of size $-r/(r-2)$ (resp.\ $-r/2(r-1)$) for some $2<r\leq\infty$. Assume that there exists a triangular constant array $c_{nt}$ such that
    \[
        \sup_{n\geq1}  \sup_{1\leq t \leq n} (\norm{X_{nt}}_r+d_{nt})/c_{nt} < \infty \qquad \text{and} \qquad 
        \sup_{n\geq1} \sum^n_{t=1} c_{nt}^2 <\infty.
    \]
    Under uniform mixing, $r=2$ is also permitted if $|X_{nt}|^2/c_{nt}^2$ is uniformly integrable. Assume that the kernel function $\kappa : \bbr \to [-1,1]$ satisfies the following conditions:
    \begin{itemize}
        \item $\kappa$ is continuous at $0$ and all but a finite number of points,
        \item $\kappa(0)=1$, $\kappa(x)=\kappa(-x)$ for all $x\in\bbr$,
        \item and 
        \[
            \int^\infty_{-\infty} |\kappa(x)| \, dx < \infty \qquad \text{and} \qquad
            \int^\infty_{-\infty} |\psi(\xi)| \, d\xi < \infty,
        \]
        where $\psi(\xi) = (2\pi)^{-1} \int^\infty_{-\infty} \kappa(x) e^{i \xi x} \, dx$.
    \end{itemize}
    Moreover, assume that the bandwidth $b_n$ satisfies $\lim_{n\to\infty} (b_n^{-1} + b_n  \max_{1\leq t \leq n} c_{nt}^2)=0$. \\
    Then, $\hat{\Omega}_n$ is asymptotically equivalent to $\Omega_n$, i.e.,
    \[
        \hat{\Omega}_n - \Omega_n \xrightarrow{\bbp} 0.
    \]
\end{theorem}

From the proof of \citet{dejongdavidson} we see that the case $r=\infty$ is already covered by the authors. The only critical point is whether $(X_{nt})$ remains a mixingale of size $-1/2$ with respect to $\mathcal{F}_{nt}:=\sigma(Z_{nt}, Z_{n,t-1}, \dots)$. This is indeed true, which is evident from application of Proposition~\ref{prop: NED and mixingales}.

\end{document}